\documentclass[11pt]{amsart}
\usepackage{amstext,amsmath,amssymb,amsfonts,orcidlink}%
\usepackage{amsthm}
\usepackage{xcolor}
\usepackage{manyfoot}
\usepackage[utf8]{inputenc}
\usepackage[english]{babel}
\usepackage[T1]{fontenc} 
\usepackage{comment}
\usepackage{braket,mathtools}
\usepackage{hyperref,csquotes}
\usepackage[english,capitalize]{cleveref}
\usepackage{float}
\usepackage{enumitem}
\usepackage{wrapfig}   
\usepackage[a4paper,twoside,top=1.7cm, bottom=1.5cm, left=1.5cm, right=1.5cm]{geometry}
\usepackage{tikz}
\usetikzlibrary{patterns}

\definecolor{lava}{rgb}{0.81, 0.06, 0.13}
\definecolor{newblue}{rgb}{0.2, 0.3, 0.85}
\definecolor{mygreen}{rgb}{0.0, 0.5, 0.0}
\hypersetup{colorlinks=true, linkcolor=newblue, citecolor=newblue, urlcolor  = newblue}

\usepackage[maxbibnames=99,backend=biber, sorting=nyt, url=false, isbn=false, style=alphabetic]{biblatex}
\numberwithin{equation}{section}
\DeclareMathOperator{\dist}{dist}
\newcommand{\res}[1]{\left. #1 \right|}
\newcommand{\N}{\mathbb{N}}
\newcommand{\Z}{\mathbb{Z}}
\newcommand{\R}{\mathbb{R}}

\renewcommand{\S}{\mathbb{S}} 
\newcommand{\D}{\mathbb{D}} 
\renewcommand{\epsilon}{\varepsilon}
\newcommand{\eps}{\varepsilon}
\renewcommand{\theta}{\vartheta}
\renewcommand{\rho}{\varrho}
\newcommand{\de}{\,{\rm d}} 
\renewcommand{\d}{{\rm d}} 
\newcommand{\st}{\ensuremath{\ :\ }} 
\newcommand{\Lric}{\lambda_{\rm Ric}}
\newcommand{\Ric}{{\rm Ric}}

\theoremstyle{plain}
\newtheorem{theorem}{Theorem}[section]
\newtheorem{proposition}[theorem]{Proposition}
\newtheorem{lemma}[theorem]{Lemma}
\newtheorem{corollary}[theorem]{Corollary}
\theoremstyle{remark}

\newtheorem{remark}[theorem]{Remark}
\theoremstyle{definition}
\newtheorem{definition}[theorem]{Definition}

\AddToHook{env/proposition/begin}{\crefalias{theorem}{proposition}}
\AddToHook{env/lemma/begin}{\crefalias{theorem}{lemma}}
\AddToHook{env/corollary/begin}{\crefalias{theorem}{corollary}}
\AddToHook{env/example/begin}{\crefalias{theorem}{example}}
\AddToHook{env/remark/begin}{\crefalias{theorem}{remark}}
\AddToHook{env/definition/begin}{\crefalias{theorem}{definition}}
\crefname{theorem}{Theorem}{Theorems}
\crefname{proposition}{Proposition}{Propositions}
\crefname{lemma}{Lemma}{Lemmas}
\crefname{corollary}{Corollary}{Corollaries}
\crefname{example}{Example}{Examples}
\crefname{remark}{Remark}{Remarks}
\crefname{definition}{Definition}{Definitions}

\begin{document}

\title[Warped product spectral splitting]{Sharp warped product spectral splitting and applications}

\author{Stefano Mannella}
\address{Stefano Mannella, Scuola Internazionale Superiore di Studi Avanzati, Via Bonomea 265, 34136 Trieste, Italy} \email{smannell@sissa.it}

\author{Marco Pozzetta}
\address{Marco Pozzetta, Politecnico di Milano, Via Bonardi 9, 20133 Milano, Italy} \email{marco.pozzetta@polimi.it}

\date{\today}

\begin{abstract}
We prove that if a complete noncompact $3$-dimensional Riemannian manifold $(M,g)$ has at least two ends and satisfies the spectral curvature condition $\lambda_1(-\gamma\Delta+\lambda_{\rm Ric})\geq 0$ for the critical parameter $\gamma=2$, then $M$ splits isometrically as a warped product over a compact cross-section. We show that the analogous result does not hold in dimensions $n\neq 3$ for the corresponding critical value $\gamma = \frac{4}{n-1}$, including dimension $2$.

We provide applications of the main result, including a rigidity result for $\delta$-stable CMC and minimal $3$-dimensional immersions, and a classification of noncompact manifolds of any dimension with nonnegative Ricci curvature in the spectral sense in relation to their codimension one homology.
\end{abstract}

\maketitle



\vspace{-0.7cm}

\section{Introduction}

In this paper we investigate splitting-type theorems for Riemannian manifolds with suitable notions of lower curvature bounds. Manifolds are always assumed to be smooth, connected and without boundary, of dimension $n\ge2$. The celebrated Cheeger--Gromoll splitting theorem \cite{CheegerGromoll} is the foundational result in the topic. It states that if a complete Riemannian manifold $(M^n,g)$ with nonnegative Ricci curvature contains an infinite minimizing geodesic, then $(M,g)$ is isometric to a product $(\R\times N,\mathrm{d}t^2+g_N)$, for some manifold $(N^{n-1},g_N)$. In particular, if $\Ric \ge 0$ and $M$ has at least two ends, then $(M,g)$ splits isometrically as above, for some compact manifold $(N^{n-1},g_N)$.


In the last few years, we have witnessed a growing interest in the following weaker notion of lower bound on the Ricci curvature. Let $(M,g)$ be a complete Riemannian manifold and let $\gamma\ge 0$. We say that $(M,g)$ has nonnegative Ricci curvature in the spectral sense, and we write
\begin{equation}\label{eq:NotationLambda1}
\lambda_1(-\gamma \Delta + \Lric) \ge 0,
\end{equation}
if there exists a positive $C^{2,\alpha}_{\rm loc}$ function $u_0:M\to (0,\infty)$ that solves $-\gamma\Delta u_0 + \Lric u_0 \ge 0$ pointwise on $M$, where
\[
\Lric:M \to \R , \qquad \Lric(p) := \min_{\substack{v \in T_pM \\ |v|=1}} \Ric(v,v),
\]
denotes the pointwise least eigenvalue of $\Ric$ on $T_pM$.
It is well-known that $\lambda_1(-\gamma \Delta + \Lric) \ge 0$ is equivalent to the nonnegativity of the quadratic form $Q(\varphi, \varphi) := \int_M \gamma |\nabla \varphi|^2 + \Lric \varphi^2$ for all $\varphi \in C^\infty_c(M)$ \cite{Fischer-Colbrie-Schoen}.
Notice that $\Ric\ge0$ if and only if $\Lric\ge0$ if and only if \eqref{eq:NotationLambda1} holds with $\gamma=0$; and the higher $\gamma$, the weaker condition \eqref{eq:NotationLambda1} is.

Spectral curvature lower bounds naturally arise from nonnegativity of the second variation of the area functional of stable minimal submanifolds. Conditions like \eqref{eq:NotationLambda1} already appear in the classical works \cite{Fischer-Colbrie-Schoen, GromovLawson83, SchoienYau79StructureMnfPositiveScalar, SchoenYauThreeMnf82}. More recently, a more systematic study of the geometry of manifolds satisfying spectral curvature lower bounds, see e.g. \cite{AX24} and references therein, has led to several applications, such as the resolution of the stable Bernstein problem in ambient dimensions $4, 5, 6$ \cite{ChodoshLiBernstein2, ChodLiMinterStryker, Mazet} (see \cite{ChodoshLiBernstein1, CatinoMastroliaRoncoroniBernstein, CabreCatinoMariMastroliaRoncoroni, LynchNewBernstein} for additional proofs in low dimensions; the problem in ambient dimension $7$ has been addressed in \cite{HongLiWangBernsteinR7}), as well as to topological applications \cite{ChodoshliSoapBubbles24, ChodoshLiLiokumovich, ChenChuZhu25Aspherical}.

\medskip

A sharp splitting theorem under the assumption of nonnegative Ricci curvature in the spectral sense has been proved in \cite{AntonelliPozzettaXu, CatinoMariMastroliaRoncoroni} independently. The result yields the analogue of the two-ended case in \cite{CheegerGromoll}, relaxing the pointwise lower bound on the Ricci curvature to the spectral notion defined above.

\begin{theorem}[{\cite{AntonelliPozzettaXu, CatinoMariMastroliaRoncoroni}}]\label{thm:SpectralSplittingAPX}
    Let $n\geq 2$, $\gamma<\frac{4}{n-1}$, and let $(M^n,g)$ be an $n$-dimensional complete noncompact Riemannian manifold. Assume that $M$ has at least two ends and satisfies
    \begin{equation*}
        \lambda_1(-\gamma\Delta+\Lric)\geq0.
    \end{equation*}
    Then $\Ric\geq0$ on $M$. In particular, $(M,g)$ is isometric to a product $(\R\times N,\mathrm{d}t^2+g_N)$ for some compact manifold $(N^{n-1},g_N)$ with nonnegative Ricci curvature.
\end{theorem}

A third proof of \cref{thm:SpectralSplittingAPX} was later found in \cite{HongWang25}, dealing also with the case of manifolds with boundary; see also \cite{AntonelliLiSweeney26} for a further extension. Very recently, in \cite{HongWang26Busemann}, a spectral splitting theorem has been proved under the existence of an infinite curve that minimizes a suitably weighted length, extending the proof in \cite{CheegerGromoll}. A generalization can be found in \cite{Yeung25}.\\
\cref{thm:SpectralSplittingAPX} is sharp in two ways (see \cite[Section 4]{AntonelliPozzettaXu}). First, it can be easily seen by considering a compact perturbation of the Euclidean space that, for $n\ge3$, replacing the two-ended assumption with the existence of a line does not imply the splitting conclusion. Second, the range $\gamma <\frac{4}{n-1}$ is sharp for any $n\ge2$. A simple example is provided by
\[
    (M^n,g)=\big(\R\times\mathbb T^{n-1},\mathrm{d}t^2+e^{2t}g_{\mathbb T^{n-1}}\big),
\]
which is a hyperbolic manifold such that $\lambda_1(-\frac{4}{n-1}\Delta + \Lric) \ge 0$. Note that the Ricci curvature is constantly negative in this example and $(M,g)$ is not isometric to a Riemannian product. However, $(M,g)$ has the structure of a warped product.

\medskip

The first aim of the present paper is to investigate whether taking $\gamma=\frac{4}{n-1}$ in \cref{thm:SpectralSplittingAPX} forces $(M,g)$ to have at least the structure of a warped product. It turns out that the answer to this question is positive in dimension $3$, while it is negative in all other dimensions, including $n=2$. We will then provide applications of such $3$-dimensional warped spectral splitting theorem that sharpen and extend previous results.

\subsection{Main result and its sharpness} 

Our $3$-dimensional warped spectral splitting theorem reads as follows.

\begin{theorem}\label{thm:MainSplitting}
Let $(M^3,g)$ be a $3$-dimensional complete noncompact Riemannian manifold. Assume that $M$ has at least two ends and satisfies
    \begin{equation}\label{eq:SpectralHypothesisMain}
        \lambda_1(-2\Delta+\lambda_{\rm Ric})\geq0.
    \end{equation}
    Then there exists a compact Riemannian manifold $(N^2,g_N)$ and a positive smooth function $f:\R\to(0,\infty)$ such that $(M,g)$ is isometric to the warped product $(\R\times N , \d t^2 + f^2(t) g_N)$.\\
    Moreover $\Lric = \Ric(\partial_t,\partial_t) = -2 \frac{f''}{f}$ on $M$.
\end{theorem}

The proof of \cref{thm:MainSplitting} is based on a variational approach that involves the theory of $\mu$-bubbles. We refer to \cref{sec:Strategy} for a sketch of the proof. We just mention here that the approach employed in the present work and in \cite{AntonelliPozzettaXu} gives an alternative proof of the two-ended case of the Cheeger--Gromoll splitting theorem in any dimension (see \cref{sec:Strategy}).

Warped product splitting theorems have been widely studied in the literature \cite{Kasue83, CheegerColding96, LiWangI, LiWangII, LiWangAsens, Wylie17, GigliMarconi25}. Versions of \cref{thm:MainSplitting} for closed manifolds have appeared in \cite[Proposition 3.5, Corollary 3.6]{BourCarron17}, relying on different methods. Particularly relevant for our framework is the work \cite{LiWangAsens}, where the authors establish warped product splitting results in all dimensions, assuming the validity of a weighted Poincaré inequality together with structural assumptions (a partial refinement of this result has also been provided in \cite{ChengZhou09}). In fact, we will be able to improve the $3$-dimensional result in \cite{LiWangAsens} as a corollary of \cref{thm:MainSplitting} (see \cref{cor:LiWang} below).
Finally, we mention that warped product splitting results have recently appeared in \cite{ChaiSun26, Sun26} on compact manifolds and under suitable topological and spectral conditions, exploiting a $\mu$-bubble approach. Our \cref{thm:MainSplitting} (together with \cref{thm:Examples} below) answers \cite[Question 4.1]{Sun26}.

\smallskip

We now comment on the sharpness of \cref{thm:MainSplitting}, starting from the fact that it does not hold in dimension $n\neq 3$.

\begin{theorem}[{cf. \cref{counterexamplen2}, \cref{thm:CounterexampleHighDim}}]\label{thm:Examples}
Let $n \in \N$ with $n=2$ or $n \ge 4$. Then there exists an $n$-dimensional complete noncompact Riemannian manifold $(M^n, g)$ such that $M$ has two ends, there holds
    \begin{equation}
        \lambda_1\left( -\frac{4}{n-1}\Delta+\lambda_{\rm Ric}\right)\geq0,
    \end{equation}
and $(M,g)$ is not isometric to a warped product manifold.
\end{theorem}

Further observations on the sharpness of \cref{thm:MainSplitting} are contained in the next two remarks.

\begin{remark}
It is in general not possible to state further structural properties of the warping function $f$ in \cref{thm:MainSplitting}. Indeed, the warped product $(M,g)=( \R \times \S^2, \d t^2 + \eps^2 f^2(t) g_{\S^2})$ satisfies
\[
\Ric(\partial_t, \partial_t) = - 2 \frac{f''}{f},
\qquad
\Ric(v,v) = -\frac{f''}{f} + \frac{1-\eps^2 (f')^2}{\eps^2 f^2},
\]
and the function $u_0:=f^{-1}$ satisfies $-2\Delta u_0 + \Ric(\partial_t, \partial_t)u_0=0$.
In particular, for any smooth function $f:\R\to [1,2]$ with bounded first and second derivatives there exists $\eps>0$ such that $(M,g)$ satisfies $\lambda_1(-2\Delta+\lambda_{\rm Ric})\geq0$. The same holds for any convex function $f:\R\to (0,\infty)$ with bounded first derivative. Also, taking $f(t)=e^t$ and $\eps=1$ yields a further example with no uniform bounds on derivatives of $f$.
\end{remark}

\begin{remark}
The claim of \cref{thm:MainSplitting} no longer holds under the assumption $\lambda_1(-\gamma \Delta + \Lric)\ge0$ for some $\gamma>2$. Indeed, consider for instance the hyperbolic warped product $(M,g) = (\R\times \mathbb{T}^{2} , \d t^2 + e^{2t} g_{\mathbb{T}^{2}})$. Then $u_0:=e^{-t}$ satisfies $\Delta u_0<0$ and $-\gamma' \Delta u_0 +\Lric u_0 >0$ pointwise on $M$, for any $\gamma' > 2$. We can perturb the metric of $M$ on an unbounded set of the form $\cup_i B_{r_i}(p_i)$, for $r_i\searrow0$ and for a sequence $p_i \in M$ diverging along both ends, so that if the perturbation is sufficiently small in $C^2$ in each ball, then, by continuity, we will have $-\gamma \Delta u_0 + \Lric u_0 \ge 0$ for some $\gamma \in (2,\gamma')$ (the idea is analogous to \cite[Remark 4.2]{AntonelliPozzettaXu}). However $M$ endowed with the perturbed metric has in general no ends isometric to an end of a warped product.
\end{remark}

\subsection{Applications}

We provide three applications of the main \cref{thm:MainSplitting}. The first one concerns the rigidity of $\delta$-stable CMC or minimal immersions.

\begin{definition}
Let $\delta \in (0,1]$. A complete two-sided CMC immersed hypersurface $M^{n}\to (L^{n+1},g_L)$ is said to be $\delta$-stable if
\[
\int_M |\nabla \varphi|^2 - \delta (|B|^2 +\Ric_L(\nu,\nu))\varphi^2 
\ge 0,
\]
for any $\varphi \in C^\infty_c(M)$, where $B$ is the second fundamental form of the immersion.
\end{definition}

Two guiding questions in the topic are represented by Do Carmo's problem \cite{DoCarmo89Problem}, asking whether a complete noncompact (weakly) stable CMC hypersurface two-sided immersed in Euclidean space must be minimal, and the $\delta$-stable Bernstein problem, asking for the least $\delta>0$ such that a complete $\delta$-stable minimal two-sided immersed hypersurface in the Euclidean space $\R^n$, for $n\le 7$, must be flat. A non-exhaustive list of contributions on Do Carmo's problem includes \cite{Silveira87, LopezRos89, Frensel96, Cheng06, ElbertNelliRosenberg07, ChenHongLi25, Miranda26}, which address the problem in the finite index framework as well, up to ambient dimension $6$. Very recently, in \cite{Niu26DoCarmoProblem}, the problem has been addressed in any dimension under a properness assumption. Do Carmo's problem under a $\delta$-stability assumption has been considered in \cite{TinagliaZhou26, NelliPontuale26}. We refer to \cite{HongLiWang24} and to references therein for results on the $\delta$-stable Bernstein problem.

Let $n\ge 3$. In \cite{TamZhou09}, it has been proved that the catenoid in $\R^{n+1}$ is $\frac{n-2}{n}$-stable\footnote{For the convenience of the reader, we recall the definition of catenoid and we write its metric as a warped product in \cref{sec:Catenoids}.}. After \cite{FuLi10, PigolaVeronelli12}, we know that a complete $\delta$-stable two-sided minimal immersion $M^n\to \R^{n+1}$ with suitable integrability of the second fundamental form is a flat hyperplane if $\delta >\frac{n-2}{n}$, and it is either a flat hyperplane or a catenoid if $\delta\ge \frac{n-2}{n}$. For dimensions $n=3,4$ and in the regime $\delta>\frac{n-2}{n}$, assumptions on the second fundamental form have been recently removed in \cite{CatinoMariMastroliaRoncoroni, Ranieri26}.\\
In dimension $n=3$ and for $\delta \ge \frac13$, it is proved in \cite[Theorem 1.13]{CatinoMariMastroliaRoncoroni} that either $M$ must have only one end or the immersion is a catenoid; in fact, the authors also have a more general result characterizing additional necessary conditions for $\frac13$-stable minimal immersions with two ends in manifolds with nonnegative sectional curvature, see \cite[Theorem 4.1]{CatinoMariMastroliaRoncoroni}.\\
As a corollary of \cref{thm:MainSplitting}, we can improve the previous results by proving that a complete $\frac13$-stable two-sided minimal immersion in a manifold with nonnegative $\Ric_2$ intermediate curvature either has one end, or it is a totally geodesic product, or it is a warped product with the same warping function as a catenoid, which we call \emph{a generalized catenoid}. The result is contained in \cref{thm:NEWcatenoideINTRO} below, which also applies to certain $\delta$-stable CMC immersions, after introducing the needed definitions of $\Ric_2$ curvature and generalized catenoid.

\begin{definition}
Let $(L^4,g_L)$ be a Riemannian manifold. We say that it has nonnegative $2$-intermediate Ricci curvature, and we write $\Ric_{2,L} \ge0$, if
\[
\Ric_{2,L}(e,v_1,v_2) := R_L(e,v_1,v_1,e) + R_L(e, v_2,v_2,e) \ge0,
\]
for any triple of orthonormal vectors $e,v_1,v_2$ on $L$.
\end{definition}

On a manifold $(L^4,g_L)$, nonnegativity of $\Ric_{2,L}$ is an intermediate curvature lower bound that interpolates between nonnegative sectional curvature and nonnegative Ricci curvature, i.e.
\[
{\rm Sect}_L \ge 0 \quad \implies \quad  \Ric_{2,L} \ge0  \quad \implies \quad  \Ric_L  \ge 0.
\]

We also introduce the following definition.

\begin{definition}
We say that a warped product $(M^n,g) = (\R \times N, \d t^2 + f^2(t) g_N)$ over a compact manifold $(N^{n-1}, g_N)$, for a smooth positive function $f$, is a generalized catenoid if $f$ solves
\begin{equation}\label{eq:ODECatenoid}
(f')^2 + \frac{1}{n-1} f f'' \equiv 1 \qquad\text{
on $\R$.}
\end{equation}
\end{definition}

Roughly speaking, we call generalized catenoid a warped product whose warping function solves the same ODE as the warping function of a catenoid in $\R^{n+1}$ (see \cref{sec:Catenoids}).

\begin{theorem}[{cf. \cref{thm:NEWcatenoideFULL}}]\label{thm:NEWcatenoideINTRO}
Let $M^3\to (L^4, g_L)$ be a complete, two-sided, $\delta$-stable CMC immersed hypersurface, and denote by $g$ the induced metric on $M$. Suppose that
\begin{itemize}
    \item either $\delta\ge \frac{1}{2\sqrt{2}}$,
    \item or $\delta\ge \frac13$ and the immersion is minimal.
\end{itemize}
If $\Ric_{2,L} \ge0$, then one of the following holds.
\begin{enumerate}
\itemsep0.2cm

    \item $M$ has one end.

    \item The immersion is totally geodesic and there exists a compact Riemannian manifold $(N^2,g_N)$ with Gaussian curvature $K_N\ge 0$ such that $(M,g)$ is isometric to the product $(\R\times N , \d t^2 + g_N)$. Moreover, $R_L(\nu, \cdot, \cdot, \cdot) = R_L(\partial_t, \cdot,\cdot,\cdot)=0$ along $M$.

    \item The immersion is minimal, it is not totally geodesic, and $(M,g)$ is isometric to a generalized catenoid $(\R \times N, \d t^2 + f^2(t) g_N)$.\\
    Moreover, $R_L(\nu, \cdot, \cdot, \cdot) = R_L(\partial_t, \cdot,\cdot,\cdot)=0$ along $M$, $(N^2, g_N)$ has Gaussian curvature $K_N>0$, and the second fundamental form has an eigenvalue of multiplicity one and an eigenvalue of multiplicity two at any point.
\end{enumerate}

If $L=\R^4$, then either $M$ has one end, or $M\to \R^4$ is a catenoid.
\end{theorem}

The previous \cref{thm:NEWcatenoideINTRO} follows from \cref{thm:NEWcatenoideFULL}, which records further assertions. We stress that in both items (2) and (3) in \cref{thm:NEWcatenoideINTRO} we get that the immersion is minimal, in connection with Do Carmo's problem for $\delta$-stable CMC immersions in more general ambient spaces.\\
The proof of \cref{thm:NEWcatenoideFULL} follows from the fact that $\delta$-stability implies a spectral condition stronger than \eqref{eq:SpectralHypothesisMain}, see \cref{lem:CondizioniSpettraliImmersions} (notice, however, that the three-dimensional version of \cref{thm:SpectralSplittingAPX} was not sufficient to deduce \cref{thm:NEWcatenoideINTRO}). Hence, in the two-ended case, the immersion is already isometric to a warped product by \cref{thm:MainSplitting}. It is then an exercise to deduce the various rigidity properties on the immersion stated in \cref{thm:NEWcatenoideFULL}. 

\medskip

Our second application concerns the full characterization of noncompact manifolds with nonnegative Ricci curvature in the spectral sense in relation to the codimension one homology. We prove the result in any dimension, as a consequence of \cref{thm:MainSplitting} and \cref{thm:SpectralSplittingAPX}.

\begin{theorem}[Codimension one homology]\label{thm:Codimension1Homology}
Let $n \in\N$ with $n\ge 2$, $\gamma \ge 0$, and let $G$ be an abelian group.
Let $(M^n,g)$ be an $n$-dimensional complete noncompact Riemannian manifold such that
    \begin{equation}\label{eq:SpectralAssumptionHomology}
        \lambda_1(-\gamma\Delta+\lambda_{\rm Ric})\geq0.
    \end{equation}
Then the following holds.
\begin{enumerate}
\itemsep0.2cm

    \item If $n=3$ and $\gamma=2$, then either $H_2(M;G)\cong 0$ or one of the two following possibilities occurs.
    \smallskip
    
    \begin{itemize}
\itemsep0.2cm

        \item The manifold $(M,g)$ is isometric to a warped product $(\R\times N , \d t^2 + f^2(t) g_N)$, for some compact $(N^2,g_N)$ and $f:\R\to(0,\infty)$.\\
        Moreover: $H_2(M;G)\cong G$ if $M$ is orientable; $H_2(M;G) \cong \ker (G \overset{\times 2}{\longrightarrow} G)$ if $M$ is non orientable.
        
        \item The manifold $(M,g)$ is isometric to the one-ended warped quotient
        \[
        \frac{(\R\times N , \d t^2 + f^2(t) g_N)}{(t,x) \sim (-t, J(x))},
        \]
        for some compact $(N^2,g_N)$, an even function $f:\R\to(0,\infty)$, and an isometry $J:N\to N$ such that $J^2={\rm id}_{{N}}$ without fixed points.\\
        Moreover: $H_2(M;G) \cong \ker (G \overset{\times 2}{\longrightarrow} G)$ if $M$ is orientable, or if $M$ and $N/\Braket{J}$ are both non orientable; $H_2(M;G)\cong G$ if $M$ is non orientable and $N/\Braket{J}$ is orientable.
    \end{itemize}

    \item If $n=3$ and $\gamma<2$, or $n\neq 3$ and $\gamma < \tfrac{4}{n-1}$, then either $H_{n-1}(M;G)\cong 0$ or one of the two following possibilities occurs.
    \smallskip
    
    \begin{itemize}
\itemsep0.2cm

        \item The manifold $(M,g)$ is isometric to a product $(\R\times N , \d t^2 + g_N)$, for some compact $(N^{n-1},g_N)$.\\
        Moreover: $H_{n-1}(M;G)\cong G$ if $M$ is orientable; $H_{n-1}(M;G) \cong \ker (G \overset{\times 2}{\longrightarrow} G)$ if $M$ is non orientable.
        
        \item The manifold $(M,g)$ is isometric to the one-ended quotient
        \[
        \frac{(\R\times N , \d t^2 + g_N)}{(t,x) \sim (-t, J(x))},
        \]
        for some compact $(N^{n-1},g_N)$ and an isometry $J:N\to N$ such that $J^2={\rm id}_{{N}}$ without fixed points.\\
        Moreover: $H_{n-1}(M;G) \cong \ker (G \overset{\times 2}{\longrightarrow} G)$ if $M$ is orientable, or if $M$ and $N/\Braket{J}$ are both non orientable; $H_{n-1}(M;G)\cong G$ if $M$ is non orientable and $N/\Braket{J}$ is orientable.
    \end{itemize}
\end{enumerate}
\end{theorem}

The analogous characterization of noncompact manifolds with nonnegative Ricci in terms of codimension one homology is a classical result due to \cite{ShenSormani}, after \cite{Sormani01LoopsToInfinity}. However, the previous results cleverly build upon the Cheeger--Gromoll splitting theorem, exploiting explicitly the line version of the theorem. Recalling that our spectral splitting theorems only hold under the weaker two-endedness assumption, the proof of \cref{thm:Codimension1Homology} cannot be just the repetition of the argument in \cite{ShenSormani} using the splitting \cref{thm:SpectralSplittingAPX,thm:MainSplitting}. In fact, the proof of \cref{thm:Codimension1Homology} relies on a topological lemma stating that a manifold with nontrivial codimension one homology must have a finite covering with at least two ends, see \cref{lem:2EndCovering}. Hence applying \cref{thm:SpectralSplittingAPX} or \cref{thm:MainSplitting}, it follows that a manifold as in \cref{thm:Codimension1Homology} with nontrivial $H_{n-1}$ group must be a quotient of a (warped) product with compact cross section. This easily establishes the alternatives in the previous theorem, and, in fact, this yields an alternative proof of the main result in \cite{ShenSormani} as an application of just the two-ended version of the Cheeger--Gromoll splitting theorem.

\bigskip

Our last application is an improvement on the $3$-dimensional case of \cite[Theorem B]{LiWangAsens}.

\begin{corollary}\label{cor:LiWang}
Let $(M^3,g)$ be a $3$-dimensional complete noncompact Riemannian manifold. Suppose there exists a nonnegative continuous function $\rho:M\to [0,+\infty)$ such that
\begin{equation}\label{eq:LiWangAss}
    \Ric \ge -2\rho, \qquad \int_M |\nabla \varphi|^2 \ge \int_M \rho \varphi^2,
\end{equation}
for any $\varphi\in C^\infty_c(M)$. Then
\begin{itemize}
    \item either $M$ has one end;

    \item or there exists a compact Riemannian manifold $(N^2,g_N)$ and a positive smooth function $f:\R\to(0,\infty)$ such that $(M,g)$ is isometric to the warped product $(\R  \times N , \d t^2 + f^2(t) g_N)$. Moreover, $\rho$ only depends on $t$, $\rho = f'' / f$. If also $\rho\not\equiv0$, then at least one end of $(M,g)$ is nonparabolic.
\end{itemize}
\end{corollary}

Assumption \eqref{eq:LiWangAss} is simply stronger than \eqref{eq:SpectralHypothesisMain}, hence the warped product structure follows in the two-ended case. Comparing with \cite[Theorem B]{LiWangAsens}, \cref{cor:LiWang} removes both the assumption that asks for completeness of the metric $\rho g$, and the assumed controlled growth at infinity on $\rho$.

\subsection{Strategy of the proof of \cref{thm:MainSplitting}}\label{sec:Strategy}

The core of the proof is the existence, for each $p \in M$, of a specific open set $\Omega_p$ that minimizes the weighted perimeter
\[
\Omega \mapsto \int_{\partial \Omega} u_0^2,
\]
with respect to compact perturbations, where $u_0$ is a positive function solving $-2\Delta u_0 + \Lric u_0 \ge 0$, such that $p$ is contained in a connected component $\Sigma_p$ of the boundary of $\Omega_p$ with finite area. To construct such $\Omega_p$, we employ a surface capturing technique. This classically consists in a slight modification of the metric around a point in order to ensure that particular minimizing surfaces pass close to it, see e.g. \cite{Liu, CCE, CEM}. In this work we obtain $\Omega_p$ as a limit of $\mu$-bubbles, i.e. open sets that solve a particular prescribed mean curvature minimization problem, first employed in geometric problems by Gromov in \cite{GromovPositiveCurvature}. In our setting, we modify the function $u_0$ into new functions $u_k$ instead of the metric, as already done in \cite{AntonelliPozzettaXu}, together with a choice of the potential function $h_k$ that already appeared in \cite{Zhu23JDG}. This leads to the $\mu$-bubble functional
\[
\Omega \mapsto \int_{\partial \Omega} u_k^2 - \int_\Omega h_k \, u_k^2,
\]
whose minimizers $E_k$ tend to $\Omega_p$. The key choices of $u_k, h_k$ guarantee the existence of a nonempty limit such that $u_0$ is constant on $\Sigma_p$, along with further strong rigidity properties on the extrinsic curvature of $\Sigma_p$. This is where the assumption $n=3$ plays a crucial role, for algebraic reasons: it can be checked that nonnegativity of the second variation implies such strong rigidities exactly in the case $n=3$.

If we knew that $\Sigma_p$ were compact for some $p \in M$, we would be able to directly conclude, as we prove in \cref{lemma:theoremfollowsfromcompactness}. In the general case, we want to construct a foliation near each $\Sigma_p$ by surfaces that possess similar rigidity properties, see \cref{prop:ExistenceNiceSurfaces}. To find a leaf close to $\Sigma_p$ and disjoint from it, we set up an obstacle problem for our $\mu$-bubbles, which is, as far as the authors know, a simple yet new idea in this context. This step uses a refined modification of the function $u_0$, and it is inspired by \cite{HongWang25}. Using this foliation, in \cref{prop:LocalWarpedProduct} we are able to show that the flow generated by the vector field $\nabla u_0/|\nabla u_0|$ induces a local warped structure around each $\Sigma_p$ such that $p$ is not an accumulation point of $Z\setminus \Sigma_p$, where $Z$ is the critical set of $u_0$. Hence, in case all points satisfy this property, the main theorem follows by a gluing argument. If instead there exists $p\in M$ that is an accumulation point of $Z\setminus \Sigma_p$, inspired by \cite{Liu, CCE}, we exploit the existence of our foliation to perform a Jacobi field computation to obtain the equation
\[
    K_{\Sigma_p} = (\partial_\nu \log u_0)^2 - \frac12 \Lric + \Ric(e,e),
\] 
for the Gaussian curvature $K_{\Sigma_p}$ of $\Sigma_p$, where $\nu$ is the outward unit normal to $\Omega_p$ and $e$ is tangent to $\Sigma_p$. We can then conclude that $K_{\Sigma_p} \ge 0$, which will imply that $\Sigma_p$ must be compact.

As a final comment, we point out that the argument yields an alternative proof of the two-ended case of Cheeger--Gromoll's theorem in any dimension. Indeed, repeating the proof of \cref{lem:GenerateMinimizerThroughPoint,lemma:RigidityOfTheLimit} with $u_0=1$ one obtains a nonempty totally geodesic hypersurface $\Sigma_p$ with finite area, which inherits nonnegativity of its intrinsic Ricci curvature from the ambient. Hence $\Sigma_p$ is compact and the splitting follows as in \cref{lemma:theoremfollowsfromcompactness} (see also \cite[Remark 3.1]{AntonelliPozzettaXu}).

\bigskip
\textbf{Addendum.} After this work was completed, we learned of the very recent \cite{SunWangZhu26}, that contains results that overlap with our main \cref{thm:MainSplitting}. The proofs of the two papers are independent and different, as well as the applications found in the two contributions.

\bigskip
\textbf{Organization.} In \cref{sec:Preliminaries} we set up the notation and we introduce some preliminary results. In \cref{sec:MainSection} we prove the main \cref{thm:MainSplitting}. In \cref{sec:Examples} we prove \cref{thm:Examples}. In \cref{sec:Applications} we apply the main result to derive the applications discussed in the Introduction.

\bigskip
\textbf{Acknowledgments.} The authors are grateful to Luciano Mari for useful discussions that led to an improvement of \cref{thm:NEWcatenoideINTRO}. The authors are members of INdAM GNAMPA and they are partially supported by project ``ANGELS'' funded by INdAM GNAMPA.

\bigskip
\textbf{AI disclosure.} All the ideas present in the paper are due to the authors. During the preparation of the paper, ChatGPT and Claude have been used to correct typos and to find references. AI tools have been also used to check computations and to perform some easy algebraic manipulations; explicitly, AI models only performed computations for the warping functions in \cref{thm:CounterexampleHighDim} after the structure of the doubly warped product was suggested by the authors, they provided a proof of the algebraic \cref{lem:Algebrico}, and generated the example in \cref{rem:LiWang}. The paper does not contain AI-generated text.

\section{Preliminaries}\label{sec:Preliminaries}

\textbf{Conventions.} Let $(M^n,g)$ be a smooth complete Riemannian manifold. 

\begin{itemize}
    \item When we write $u \in C^{2,\alpha}_{\rm loc}(U)$, for some open set $U \subset M$, we mean that $u$ is a $C^2$ function on $U$ and for any compact set $K\subset U$ there exist $\alpha \in (0,1), C>0$ such that $\| u|_K \|_{C^{2,\alpha}(K)} \le C$ (in particular, we allow $\alpha, C$ to depend on $K$).\\
    If $E_k\subset M$ is a sequence of subsets and $E\subset M$, we say that $E_k$ converges to $E$ in $C^{2,\alpha}_{\rm loc}$ on some open set $U\subset M$ (shortly, $E_k\to E$ in $C^{2,\alpha}_{\rm loc}(U)$) if for any open set $A \Subset U$ there exist $\alpha\in(0,1)$ and an open set $V$ with $\overline{A}\subset V\Subset U$ such that $\partial E \cap V$, $\partial E_k \cap V$ are of class $C^{2,\alpha}$, for $k$ large enough, and $\partial E_k \cap V$ converges to $\partial E \cap V$ in $C^{2,\alpha}$ as $k\to\infty$ (notice that $\alpha$ is allowed to depend on $A$).\\
    The analogous conventions will be adopted when saying that sets or hypersurfaces converge in $C^k_{\rm loc}(U)$, $C^{k,\alpha}_{\rm loc}(U)$, when saying that a set is of class $C^k_{\rm loc}(U), C^{2,\alpha}_{\rm loc}(U)$, as well as in case we write that a sequence of functions converges to a limit function in $C^k_{\rm loc}(U), C^{k,\alpha}_{\rm loc}(U)$.

    \item If a set $E\subset M$ has a $C^2_{\rm loc}$ boundary component $\Sigma$, the \emph{outward} unit normal to $E$ along $\Sigma$ will be denoted by $\nu$, tacitly understanding dependence on the set $E$.\\
    In such a case, we define the second fundamental form and mean curvature along the boundary component $\Sigma$ by
    \[
    B_E(X,Y):= \Braket{ \nabla^M_XY, -\nu}, \qquad H_E = {\rm Tr} (B_E),
    \]
    for any two tangent vectors $X,Y$ along $\Sigma$.
\end{itemize}

The next lemma is \cite[Lemma 2.1]{AntonelliPozzettaXu}, which is adapted from \cite{Zhu23JDG}.

\begin{lemma}\label{lemma:mu_bubble_function}
    For any $\eps\in(0,\frac12)$ there is a smooth function $\bar h_\eps:(-\frac1\eps,\frac1\eps)\to\R$ such that 
    \begin{enumerate}
        \item on $(-\frac1\eps,-1]\cup[1,\frac1\eps)$ we have
            \begin{equation}\label{eq:StimaHepsLontano}
                \bar h'_\eps+\bar h_\eps^2\geq\eps^2,
            \end{equation}
        
        \item on $[-2,2]$ we have
            \begin{equation}\label{eq:StimaHepsVicino}
                |\bar h'_\eps+\bar h_\eps^2|\leq C\eps,
            \end{equation}
            for a universal constant $C>0$.
        
        \item there holds $\bar h'_\eps<0$ on $(-\frac1\eps,\frac1\eps)$, $\bar h_\eps(0)=0$, $\lim_{x\to\pm\frac1\eps} \bar h_\eps(x)=\mp\infty$,
        
        \item $\bar h_\eps\to0$ smoothly as $\eps\to0$ on any compact subset of $\R$.
    \end{enumerate}
\end{lemma}

We will need the next standard regularity result.

\begin{lemma}\label{lem:Regularity}
Let $(M^3,g)$ be a smooth $3$-dimensional complete Riemannian manifold. Let $U \subset M$ be open and let $u, h:U \to \R$ be $C^{2,\alpha}_{\rm loc}(U)$ functions, with $u>0$. Let $F_0 \subset U$ be an open set such that $\partial F_0 \cap U$ is smooth. Suppose that $E\subset U$ is a minimizer for the functional
\[
\mathcal{P}_{u,h}(F):= \int_{\partial^* F \cap U} u^2 - \int (\chi_F - \chi_{F_0})\,  h \, u^2,
\]
among sets $F\subset U$ having locally finite perimeter in $U$, with respect to compact perturbations in $U$. 

Then, identifying measurable sets with the representative given by density one points, the following holds.
\begin{enumerate}
    \item For any open set $A\Subset U$ there exists $\alpha \in (0,1)$ such that $\partial E \cap A$ is of class $C^{2,\alpha}$.

    \item If $E_k\subset U$ is a sequence of minimizers to functionals $\mathcal{P}_{u_k, h_k}$, for $u_k, h_k \in C^{2,\alpha}_{\rm loc}(U)$ with $u_k>0$, if for any open $A\Subset U$ there exists $\beta \in(0,1)$ such that
    \[
    \sup_k \,\, \|\log u_k \|_{L^\infty(A)} + \| u_k|_{\overline{A}} \|_{C^{2,\beta}(\overline{A})} + \| h_k|_{\overline{A}} \|_{C^{2,\beta}(\overline{A})} < +\infty,
    \]
    if $E_k\to E\subset U$ in $L^1_{\rm loc}(U)$ and $E$ is of class $C^{2,\alpha}_{\rm loc}(U)$, then $E_k\to E$ in $C^{2,\alpha}_{\rm loc}(U)$.
\end{enumerate}
\end{lemma}

\begin{proof}
The lemma is a well-known Riemannian analog of Euclidean regularity and $\epsilon$-regularity theory for sets that locally minimize a prescribed mean curvature type functional. We refer the reader to \cite[Theorems 27.5, 28.1, 26.6]{MaggiBook} for corresponding results in the Euclidean space, and to \cite[Lemma B.6]{ChodoshEngelsteinSpolaor}, \cite[Theorems A.5, A.6]{AntonelliPozzettaSemola25} for standard $\eps$-regularity results for perimeter almost-minimizers in Riemannian manifolds.
\end{proof}

Finally, we record in the following lemma some rigidities inherited by limits of $\mu$-bubbles. We will apply the next result twice for two different sequences of $\mu$-bubbles.

\begin{lemma}\label{lemma:RigidityOfTheLimit}
    Let $(M^3,g)$ be a $3$-dimensional complete noncompact Riemannian manifold. Let $u_k \in C^{2,\alpha}_\mathrm{loc}(M)$ be positive functions that converge to a positive function $u$ in $C^{2,\alpha}_\mathrm{loc}(M)$. Let also $h_k \in C^{1,\alpha}_{\rm loc}(U_k)$, where $(U_k)$ is an exhaustion of $M$ by open sets with $U_k\Subset U_{k+1}$, be such that $h_k \to 0$ locally uniformly on $M$. Let $\Sigma_k \subset U_k$ be a sequence of closed embedded surfaces of class $C^{2,\alpha}$, boundary components of sets $E_k$, such that
    \begin{equation}\label{eq:vincolisullesigmak}
        H_{E_k} = h_k-2\partial_\nu \log u_k, \quad \int_{\Sigma_k} |\nabla \varphi|^2 u_k^2  \ge \int_{\Sigma_k} (|B_{E_k}|^2+\Ric(\nu,\nu)-2\nabla^2 \log u_k (\nu,\nu)+\partial_\nu h_k)\varphi^2 u_k^2 ,
    \end{equation}
    for every $\varphi \in C^{\infty}_c(\Sigma_k)$. Then the following holds.

    \begin{enumerate}
        \item For every $k$, there holds
    \begin{equation}\label{eq:mainestimate}
        \int_{\Sigma_k} |\nabla^\top \log u_k|^2+ \left( |B_{E_k}|^2 - \frac{H_{E_k}^2}{2}\right)+(\Ric(\nu,\nu)-\lambda_{\mathrm{Ric}})+(-2u_k^{-1}\Delta u_k+\lambda_{\mathrm{Ric}}) \le \int_{\Sigma_k} -\frac12h_k^2-\partial_\nu h_k,
    \end{equation}
    where $\nabla^\top$ denotes tangential gradient along $\Sigma_k$.

    \item If also $\Sigma_k \to S$ in $C^2_{\rm loc}(M)$, where $S$ is a union of boundary components of a set $E$, and
    \begin{equation}\label{eq:OtherConditions}
        \limsup_{k \to \infty} \int_{\Sigma_k} -\frac12h_k^2-\partial_\nu h_k \le 0, \qquad \lim_{k \to \infty} \int_{\Sigma_k}(-2u_k^{-1}\Delta u_k+\lambda_{\mathrm{Ric}})^{-} = 0,
    \end{equation}
    then $u$ and $\partial_\nu u$ are constant along every connected component of $S$, and
    \begin{equation}\label{eq:EquationsOnLimitingSurfaces}
        \Lric = \Ric(\nu,\nu), \quad
    B_{E} = \frac12 H_{E} g = - \partial_\nu (\log u) g , \quad 
    -2\Delta u + \Lric u=0
    \qquad \text{on $S$.}
    \end{equation}
    If in addition $\sup_k \int_{\Sigma_k} u_k^2 < +\infty$, then every connected component of $S$ has finite area.
    \end{enumerate}
\end{lemma}

\begin{proof}
Since $\Sigma_k$ is closed, we can plug $\varphi= u_k^{-1}$ in \eqref{eq:vincolisullesigmak}. Rewriting $\nabla^2 \log u_k (\nu,\nu) = -(\partial_\nu\log u_k)^2 + u_k^{-1} (\Delta u_k -\Delta^\top u_k - \partial_\nu u_k H_{E_k})$ and exploiting the assumed identity $H_{E_k} = h_k - 2 \partial_\nu \log u_k$, this readily implies \eqref{eq:mainestimate}.\\
Assume now $\Sigma_k \to S$ in $C^2_{\rm loc}(M)$ and assume \eqref{eq:OtherConditions}. Passing to the limit in \eqref{eq:mainestimate} immediately implies \eqref{eq:EquationsOnLimitingSurfaces} and that $u$ is constant on each connected component of $S$. Moreover we get $H_E = - 2 \partial_\nu \log u$ on $S$, thus $H_E$ is of class $C^{1,\alpha}_{\rm loc}$ on $S$, and $S$ is of class $C^{3,\alpha}_{\rm loc}$. Hence, tracing the Codazzi equation along $S$, using its total umbilicity from \eqref{eq:EquationsOnLimitingSurfaces}, reads 
\[
-\frac12 Y(H_E) = \sum_{i=1,2} (\nabla_{e_i} B_E)(Y,e_i) - (\nabla_Y B_E )(e_i,e_i) 
= \Ric(Y,\nu),
\]
for any tangent field $Y$ along $S$, where $\{e_1,e_2\}$ is any local orthonormal frame on $S$. However $\Lric = \Ric(\nu,\nu)$ on $S$ implies that $\nu$ is an eigenvector for $\Ric$ at points of $S$. Hence $Y\perp \nu$ implies $\Ric(Y,\nu)=0$ on $S$, thus $Y(H_E)=0$. Arbitrariness of $Y$ implies that $H_E$ is constant on any component of $S$, that is, $\partial_{\nu}\log u$ is constant on any such component. Since we already know $u$ is constant on any component of $S$, then $\partial_{\nu} u$ is constant on any such component.
Finally, on any compact set $K\subset M$ we have
\[
\int_{S\cap K} u^2 \le \liminf_k \int_{\Sigma_k} u_k^2 \le \sup_k \int_{\Sigma_k} u_k^2.
\]
Since $u$ is constant on any component of $S$, if $\sup_k \int_{\Sigma_k} u_k^2 < +\infty$, then arbitrariness of $K$ implies that any such component has finite area.
\end{proof}

\section{Proof of the main result}\label{sec:MainSection}

\begin{center}
{\em Throughout this \cref{sec:MainSection}, $(M^3,g)$ is assumed to be a $3$-dimensional complete noncompact Riemannian manifold with at least two ends such that there exists a positive function $u_0 \in C^{2,\alpha}_{\rm loc}(M)$ such that $-2 \Delta u_0 + \Lric u_0 \ge 0$.\\
For any $p \in M$ we also denote by $\phi_p:M \to \R$ a $1$-Lipschitz smooth surjective proper function such that $|\phi_p(p)|<1/2$ and $0$ is a regular value of $\phi_p$. We denote $\Omega_{0,p} := \phi_p^{-1}((-\infty,0))$.}
\end{center}

\subsection{Existence of a rigid slice through any point}

The next lemma records some technical details from the main construction in \cite{AntonelliPozzettaXu}.

\begin{lemma}\label{lem:GenerateMinimizerThroughPoint}
Let $p \in M$. Then there exist sequences $r_k, \eps_k, \delta_k, \mu_k \searrow0$ and a sequence of positive functions $ u_k \in C^{2,\alpha}_{\rm loc}(M)$ such that the following holds.
\begin{enumerate}
\item There holds
\begin{equation}\label{eq:EstimatesUk}
    \begin{cases}
        -2 \Delta  u_k + \Lric  u_k >0  & \text{in $M\setminus B_{r_k}(p)$,}\\
        -2 \Delta u_k + \Lric u_k \ge \mu_k u_k & \text{on $\phi_p^{-1}([-2,2]) \setminus B_{2 r_k}(p)$,}\\
        -2 \Delta  u_k + \Lric  u_k \ge -\delta_k  u_k  & \text{in $B_{r_k}(p)$,}
    \end{cases}
\end{equation}
and $ u_k \to u_0$ in $C^{2,\alpha}_{\rm loc}(M)$ as $k\to \infty$.

\item Letting $h_k:= 2 \bar h_{\eps_k}(\phi_p)$, the minimization problem
    \begin{equation}\label{eq:MuBubbleProblem1}
        \inf \left\{ \int_{\partial^* \Omega}  u_k^2 - \int (\chi_\Omega - \chi_{\Omega_{0,p}}) h_k  u_k^2 
        \st \Omega \Delta \Omega_{0,p} \Subset \phi_p^{-1}((-1/\eps_k, 1/\eps_k))
        \right\},
    \end{equation}
has an open solution $E_k$ of class $C^{2,\alpha}_{\rm loc}(M)$.

\item Up to passing to a subsequence, the sequence $E_k$ converges in $C^{2,\alpha}_{\rm loc}(M)$ to a nonempty limit open set $\Omega_p$. The set $\Omega_p$ is a minimizer for the weighted perimeter
\[
\Omega \mapsto \int_{\partial^* \Omega} u_0^2,
\]
with respect to compact perturbations.\\
Moreover, $p \in \partial \Omega_p$, and $u_0$ and $\partial_\nu u_0$ are constant along every connected component of $\partial \Omega_p$, every component of $\partial \Omega_p$ has finite area, and
\begin{equation}\label{eq:SliceRigidity1}
    \Lric = \Ric(\nu,\nu), \quad
    B_{\Omega_p} = \frac12 H_{\Omega_p} g = - \partial_\nu (\log u_0) g , \quad 
    -2\Delta u_0 + \Lric u_0=0
    \qquad \text{on $\partial \Omega_p$,}
\end{equation}
where $\nu$ is the outward unit normal to $\Omega_p$.
\end{enumerate}
\end{lemma}

\begin{proof}
The first item follows by repeating verbatim the construction performed in \cite{AntonelliPozzettaXu}, defining $u_k:= u_0 + a_k w_{r_k}$, where $w_{r_k}$ is given by applying \cite[Lemma 2.2]{AntonelliPozzettaXu} with respect to balls $B_{r_k}(p)$ for any chosen sequence of radii $r_k\searrow0$. Choosing $a_k>0$ converging to zero sufficiently fast, one can ensure that $u_k \to u_0$ in $C^{2,\alpha}_{\rm loc}(M)$. The construction implies the existence of some sequence $\delta_k\searrow0$ such that \eqref{eq:EstimatesUk} holds. Moreover, by continuity, there exists $\mu_k>0$ such that
\begin{equation}\label{eq:Muk}
-2 \Delta u_k + \Lric u_k \ge \mu_k u_k \qquad\text{on $\phi_p^{-1}([-2,2]) \setminus B_{2 r_k}(p)$.}
\end{equation}

Choose $\eps_k\searrow0$ with $\eps_k< \frac{\mu_k}{4C}$, where $C$ is the constant appearing in \eqref{eq:StimaHepsVicino}. Existence of $E_k$ in the second item follows by a standard direct method, see e.g. \cite[Proposition 12]{ChodoshliSoapBubbles24}. Regularity of $E_k$ follows from \cref{lem:Regularity}. The Euler--Lagrange equation for $E_k$ reads $H_{E_k} = h_k - 2 \partial_\nu \log u_k$ on $\partial E_k$, and nonnegativity of the second variation implies that any connected component of $\partial E_k$ satisfies \eqref{eq:vincolisullesigmak}. Since $\phi_p^{-1}((-1/\eps_k, 1/\eps_k))$ is bounded, then $\partial E_k$ is a finite union of closed surfaces, and \cref{lemma:RigidityOfTheLimit} applies. Since $|\phi_p(p)|<1/2$, then $B_{r_k}(p) \subset \phi_p^{-1}([-1,1])$ for $k$ large. Hence $\partial E_k \cap \phi_p^{-1}([-1,1]) \neq\emptyset $ for $k$ large, otherwise
\[
\begin{split}
  0 &\overset{\eqref{eq:mainestimate}}{\le}
\int_{\partial E_k} - \frac12 h_k^2 -\partial_\nu h_k - (-2u_k^{-1} \Delta u_k + \Lric) \\
&\le \int_{\partial E_k \setminus \phi_p^{-1}([-1,1])} 2 ( - \bar h_{\eps_k}^2 - \bar h_{\eps_k}')\circ \phi_p - (-2u_k^{-1} \Delta u_k + \Lric)
\\& 
\overset{\eqref{eq:StimaHepsLontano}}{\le}  \int_{\partial E_k \setminus \phi_p^{-1}([-1,1])}  -2\eps_k^2 -( -2 u_k^{-1} \Delta u_k + \Lric ) \overset{\eqref{eq:EstimatesUk}}{<} -2\eps_k^2 P(\partial E_k).  
\end{split}
\]
It follows that $\partial E_k \cap B_{2 r_k}(p) \neq\emptyset$ for $k$ large. Otherwise, estimating similarly as before, we find
\[
\begin{split}
    0 & \overset{\eqref{eq:mainestimate}}{\le} \int_{\partial E_k \cap \phi_p^{-1}([-2,2]) \setminus B_{2r_k}(p)} -2( \bar h_{\eps_k}^2 + \bar h_{\eps_k} ' )\circ \phi_p  -( -2 u_k^{-1} \Delta u_k + \Lric ) + \\
    &\qquad + \int_{\partial E_k \setminus \phi_p^{-1}([-2,2])} -2( \bar h_{\eps_k}^2 + \bar h_{\eps_k} ' )\circ \phi_p  -( -2 u_k^{-1} \Delta u_k + \Lric ) \\
    & \overset{\eqref{eq:StimaHepsVicino}, \eqref{eq:Muk}}{\le} ( 2 C \eps_k-\mu_k ) P(E_k, \phi_p^{-1}([-2,2]) \setminus B_{2r_k}(p))  +\\
    &\qquad+ \int_{\partial E_k \setminus \phi_p^{-1}([-2,2])} -2( \bar h_{\eps_k}^2 + \bar h_{\eps_k} ' )\circ \phi_p  -( -2 u_k^{-1} \Delta u_k + \Lric ) \\
    & \overset{\eqref{eq:StimaHepsLontano}, \eqref{eq:EstimatesUk}}{\le} ( 2 C \eps_k-\mu_k ) P(E_k, \phi_p^{-1}([-2,2]) \setminus B_{2r_k}(p)) <0,
\end{split}
\]
where in the last inequality we used that $\eps_k < \frac{\mu_k}{4C}$ and $P(E_k, \phi_p^{-1}([-2,2]) \setminus B_{2r_k}(p))>0$ as we already know that $\partial E_k \cap \phi_p^{-1}([-1,1])\neq \emptyset$ and we are assuming $\partial E_k \cap B_{2r_k}(p) = \emptyset$ by contradiction.

Finally, by minimality we have
\[
\sup_k \int_{\partial E_k} u_k^2 \le \sup_k \int_{\partial \Omega_{0,p}} u_k^2 < +\infty.
\]
Therefore, precompactness of sets of locally finite perimeter implies that, up to passing to a subsequence we find that $E_k$ converges to a limit set $\Omega_p$ in $L^1_{\rm loc}(M)$. It is standard to check that $\Omega_p$ minimizes the weighted perimeter as claimed in item (3). Moreover, $\Omega_p$ is nonempty and $p \in \partial \Omega_p$, since $\partial E_k \cap B_{2 r_k}(p) \neq\emptyset$ for $k$ large and sets $E_k$ enjoy classical local uniform density estimates (see, e.g., \cite[Lemma 2.3]{AntonelliPozzettaXu}). Hence \cref{lem:Regularity} implies that convergence of $E_k$ to $\Omega_p$ holds in $C^{2,\alpha}_{\rm loc}(M)$. Hence the second item of \cref{lemma:RigidityOfTheLimit} applies, and the rest of the claim follows.
\end{proof} 

\begin{lemma}\label{lemma:theoremfollowsfromcompactness}
Suppose $E \subset M$ is a nonempty open set that minimizes the weighted perimeter
\[
\Omega \mapsto \int_{\partial^* \Omega} u_0^2,
\]
with respect to compact perturbations. If $\partial E$ has a nonempty compact connected component, then \cref{thm:MainSplitting} holds true.
\end{lemma}
\begin{proof}
Denote by $\Sigma$ a compact connected component of $\partial E$. We know from \cref{lem:Regularity} that $\partial E$ is of class $C^{2,\alpha}_{\rm loc}$, hence $\Sigma$ is of class $C^{2,\alpha}$ for some $\alpha\in(0,1)$. We consider the one-parameter family of immersions $\Psi_t:\Sigma \to M$ such that $\Psi_0$ is the inclusion and $\partial_t \Psi_t = (u_0^{-2} \nu_t)\circ \Psi_t$, where $\nu_t$ denotes the unit normal field along $\Sigma_t:=\Psi_t(\Sigma)$ that extends the outward normal to $E$ along $\Sigma$. If $|t|$ is sufficiently small, this produces a one-parameter family of sets $E_t$ with $\partial E_t= (\partial E \setminus \Sigma) \cup \Sigma_t$ that differ from $E$ in a compact region.

Denoting by $H_t$ the mean curvature of $E_t$ along $\Sigma_t$, we want to prove that $H_t +2 \partial_{\nu_t} \log u_0 \le0$ on $\Sigma_t$ for any $t\ge0$ sufficiently small. In fact, computing the evolution of $H_t +2 \partial_{\nu_t} \log u_0$ with respect to $t$ shows that it is nonincreasing with respect to $t$. Since $H_t$ is just H\"older continuous here, we first replace $\Sigma$ with smooth surfaces $\Sigma^\eps$ such that $\Sigma^\eps\to \Sigma$ in $C^{2,\alpha}$ as $\eps\to 0$, and generate the corresponding foliation $\Sigma_t^\eps$ by flowing $\Sigma^\eps$ with respect to $\Psi_t^\eps:\Sigma^\eps\to M$, where $\partial_t\Psi_t^\eps=(u_\eps^{-2}\nu_t^\eps)\circ \Psi_t^\eps$, with $u_\eps$ smooth and $u_\eps\to u_0$ in $C^{2,\alpha}$ in a neighborhood of $\Sigma$.
With the obvious meaning of symbols, a standard direct computation shows that
\begin{equation*}
\begin{split}
    &\partial_t  \left( H_t^\eps +2 \partial_{\nu_t^\eps} \log u_\eps \right)\circ \Psi_t^\eps \\
    &= -u_\eps^{-2} \Big[
    2  | \nabla^\top \log u_\eps|^2 
    + \left(  |B_{E_t^\eps}|^2 - \frac{(H_t^\eps)^2}{2} \right) 
    +\frac12\left( H_t^\eps + 2 \partial_{\nu_t^\eps} \log u_\eps \right)^2  +\left( - 2 \frac{\Delta u_\eps}{u_\eps} + \Ric(\nu_t^\eps,\nu_t^\eps) \right)\Big] \circ {\Psi_t^\eps},
\end{split}
\end{equation*}
where $\nabla^\top$ here denotes tangential gradient along $\Sigma_t^\eps$ for any $|t|$ small enough. Integrating with respect to $t$ and letting $\eps\to0$, we find
\begin{equation}\label{eq:VariationWeightedMeanCurv}
\begin{split}
    &  \left( H_t +2 \partial_{\nu_t} \log u_0 \right)\circ \Psi_t - \left( H_0 +2 \partial_{\nu_0} \log u_0 \right)\\
    &= - \int_0^t u_0^{-2} \Big[
    2  | \nabla^\top \log u_0|^2 
    + \left(  |B_{E_s}|^2 - \frac{(H_s)^2}{2} \right) 
    +\frac12\left( H_s + 2 \partial_{\nu_s} \log u_0 \right)^2  +\left( - 2 \frac{\Delta u_0}{u_0} + \Ric(\nu_s,\nu_s) \right)\Big] \circ {\Psi_s}  \de s\\
    &\le 0,
\end{split}
\end{equation}
for any $t\ge0$ small enough, where $\nabla^\top$ here denotes tangential gradient along $\Sigma_s$ as $s$ varies.
Moreover, at time $0$, we have $H_0 + 2 \partial_{\nu_0} \log u_0 = H_E + 2 \partial_\nu \log u_0 = 0$, as $E$ is a minimizer of the weighted perimeter in the assumptions. Hence $H_t +2 \partial_{\nu_t} \log u_0 \le0$ on $\Sigma_t$ for any $t\ge0$ sufficiently small. On the other hand, computing the first variation of the given weighted perimeter implies
\begin{equation}
\frac{\d}{\d t} \int_{\partial E_t} u_0^2 
= \int_{\Sigma_t} H_t + 2 \partial_{\nu_t} \log u_0 \le 0 ,
\end{equation}
whence $t \mapsto \int_{\partial E_t} u_0^2$ is nonincreasing for $t\ge0$ small enough. Since $E$ is a minimizer, this implies $\left( H_t +2 \partial_{\nu_t} \log u_0 \right) \equiv 0$ on $\Sigma_t$ for any $t\ge0$ small enough. The identity in \eqref{eq:VariationWeightedMeanCurv} implies that, for any $t\ge0$ small enough, the function $u_0$ is constant along $\Sigma_t$, $\Sigma_t$ is totally umbilic with $B_{E_t} = \tfrac12 H_{E_t} g = - \partial_{\nu_t} (\log u_0 )g$ on $\Sigma_t$, $\Ric(\nu_t,\nu_t) = \Lric$ and $-2 u_0^{-1}\Delta u_0 + \Lric =0$ along $\Sigma_t$. Exploiting the traced Codazzi equation as at the end of the proof of \cref{lemma:RigidityOfTheLimit}, it also follows that $\partial_{\nu_t} u_0$ is constant on $\Sigma_t$.
%
Now for $t_0>0$ small enough, consider $K:=\bigcup_{t \in[0,t_0]} \Sigma_t$. As $K$ is foliated by the family $\{\Sigma_t\}$, the unit vector field $N$ on $K$ such that $N(x)=\nu_t(x)$ if $x \in \Sigma_t$ is well defined. We claim that $\nabla_NN\equiv 0$ on $K$. Indeed
\[
\nabla_NN(x) = u_0^2(x) \nabla_{u_0^{-2}N} N (x)  = 
u_0^2(x) \,   \frac{D}{\d t} \nu_t \bigg|_x =
-u_0^2(x) \nabla^\top (u_0^{-2}) (x) =0,
\]
where $\tfrac{D}{\d t} \nu_t$ denotes the covariant derivative of $\nu_t$ along the curve $t \mapsto \Psi_t$, $\nabla^\top$ denotes tangential gradient along $\Sigma_t$ and we used that $u_0|_{\Sigma_t}$ is constant.

Once the identity $\nabla_NN=0$ on $K$ is established, it is an exercise to establish that $(K,g)$ is isometric to a warped product over $\Sigma$. We sketch the argument. Let $\Psi:[0,t_0]\times \Sigma \to K$ be the diffeomorphism $\Psi(t,x):=\Psi_t(x)$, and endow $[0,t_0]\times \Sigma$ with the pullback metric $h:= \Psi^*g$. Using $\partial_t \Psi_t = (u_0^{-2}N)\circ \Psi_t$ and that $u_0\circ \Psi$ only depends on $t$, one can explicitly compute components of $h$, which yields
\[
h = u_0^{-4}\circ \Psi \de t^2 + \frac{u_0^2|_\Sigma}{u_0^2\circ \Psi} \, g_\Sigma.
\]
Changing variables into $\d s := u_0^{-2}\circ\Psi \de t$, one gets that $(K,g)$ is isometric to a warped product over $\Sigma$, and the isometry is realized by a restriction of the normal exponential map $\Phi:\R\times \Sigma \to M$.\\
We conclude by observing that $\Phi$ is a diffeomorphism establishing an isometry between $(\R\times \Sigma , \Phi^*g)$ and $(M,g)$, and $\Phi^*g = \d s^2 + f^2(s) g_\Sigma$ with $f(s) := u_0|_\Sigma / u_0\circ \Phi$. Indeed, let $S^+$ be the supremum among $S>0$ for which $\Phi$ is an embedding on $[0,S) \times \Sigma$, $\Phi^*g=\mathrm{d}s^2+f^2(s)g_\Sigma$ on $[0,S) \times \Sigma$ and every surface $\Phi(\{s\} \times \Sigma)$ is a boundary component of a minimizer $E_s$ for any $s \in [0,S)$. Suppose that $S^+ < \infty$. By continuity, the map $\Phi(S^+,\cdot)$ is an immersion with pullback metric $f(S^+)^2g_\Sigma$. As in the above construction, the set $E_{S^+}$ is still a minimizer for the weighted perimeter. Exploiting \cref{lem:Regularity}, one deduces that $\Phi(S^+,\cdot)$ is an embedding. By repeating the construction in the first part of the proof, one then contradicts maximality of $S^+$. The same argument applies for negative values of $s$. Hence $\Phi$ is an isometric embedding of a complete manifold into a connected one, therefore it is surjective.
\end{proof}

\begin{proposition}\label{prop:ExistenceNiceSurfaces}
For any $p \in M$ there exists an embedded surface $\Sigma_p \subset M$ of class $C^{2,\alpha}_{\rm loc}$ such that the following holds.
\begin{enumerate}
    \item The surface $\Sigma_p$ is a boundary component of a nonempty open set $\Omega_p$, that minimizes the weighted perimeter
    \[
    \Omega \mapsto \int_{\partial^* \Omega} u_0^2,
    \]
    with respect to compact perturbations.

    \item The surface $\Sigma_p$ is complete with respect to the metric induced by the ambient, $p \in \Sigma_p$, and the area of $\Sigma_p$ is finite.

    \item The functions $u_0$, $\partial_\nu u_0$ are constant along $\Sigma_p$, where $\nu$ is the outward unit normal of $\Omega_p$, and
    \begin{equation}\label{eq:SliceRigidity2}
    \begin{split}
        \Lric = \Ric(\nu,\nu), 
        \quad
    B_{\Omega_p} = \frac12 H_{\Omega_p} g = - \partial_\nu (\log u_0) g , 
    \quad
    K_{\Sigma_p} = (\partial_\nu \log u_0)^2 - \frac12 \Ric(\nu,\nu) + \Ric(e,e) ,
    \end{split}
    \end{equation}
    for any unit tangent vector $e$ along $\Sigma_p$, where $K_{\Sigma_p}$ denotes the Gaussian curvature of $\Sigma_p$.

    \item For every sequence $q_m \to p$, up to subsequences, there exist open sets $\tilde E_{q_m}$ with $C^{2,\alpha}_{\rm loc}$ boundary and connected components $\tilde \Sigma_{q_m}$ of $\partial \tilde E_{q_m}$ containing $q_m$, such that $u_0$ and $\partial_\nu u_0$ are constant on $\tilde \Sigma_{q_m}$, it holds
    \[
        \Lric = \Ric(\nu,\nu), \quad B_{\tilde E_{q_m}} = \frac12 H_{\tilde E_{q_m}}g=-\partial_\nu (\log u_0)g \quad \text{ on }\tilde \Sigma_{q_m},
    \]
    and $\tilde \Sigma_{q_m}$ converges in $C^{2,\alpha}_{\rm loc}(M)$ to a union of embedded surfaces containing $\Sigma_p$.
\end{enumerate}
\end{proposition}

\begin{proof}[Proof of \cref{prop:ExistenceNiceSurfaces}]
Let $p \in M$, and let $r_k, \eps_k, \delta_k , \mu_k, u_k, h_k, E_k, \Omega_p$ be given by \cref{lem:GenerateMinimizerThroughPoint}. Denote by $\Sigma_p$ the connected component of $\partial \Omega_p$ that contains $p$, and let $\Sigma_k$ be the connected component of $\partial E_k$ converging to $\Sigma_p$. We will show that such $\Sigma_p$ yields the claims. In fact, thanks to \cref{lem:GenerateMinimizerThroughPoint}, we just need to prove the last identity claimed in \eqref{eq:SliceRigidity2} and assertion (4) of the statement. We divide the proof into several steps. Notice that we will prove the last item only in the case $q_m \in M \setminus \Omega_p$ for every $m$; to treat the other case, one simply has to work inside $\Omega_p$ in \textbf{Step 1} and set up an outer obstacle problem in \textbf{Step 2}.

\medskip

\textbf{Step 1.}
We claim that there exists $\rho_0>0$, depending on $p$ and $\Sigma_p$, such that the following holds. There holds $B_{5\rho_0}(p) \subset \phi_p^{-1}([-1,1])$ and $B_{5\rho_0}(p)$ only intersects $\partial \Omega_p$ in $\Sigma_p$.
Also, letting $0<r_1<r_2/2<\rho_0$ and $q\in M\setminus\Omega_p$ with
\begin{equation}\label{eq:ChoiceQ}
    \dist(q,\Sigma_p)>r_1, \qquad \dist(p,q)<r_2/2 ,
\end{equation}
then there exist $k_0,t_0,C>0$
, with $C(\mu_k+\delta_k)<t_0$ for every $k\ge k_0$, such that the following holds.
\begin{enumerate}[label={\color{newblue}(1\alph*)}, ref=(1\alph*)]
    \item \label{it:FunctionV} There exists $v:=v_{q,r_1,r_2}\in C^\infty_c(M)$, independent of $k$, such that
    \begin{equation}\label{eq:FunctionV}
        v\le0, \qquad v < 0 \quad \text{in $B_{r_2/2}(q)$}, \qquad v=0 \quad \text{in $M\setminus B_{r_2}(q)$}, \qquad \partial_\nu v<0 \quad \text{along $\Sigma_k\cap \{v < 0\}$}
    \end{equation}
    for every $k\ge k_0$, where $\nu$ denotes the outward unit normal to $E_k$.

    \item \label{it:Perturbation} For $k\ge k_0$ and $t\in(C(\mu_k+\delta_k),t_0)$, the function $\tilde u_{k,t} \coloneqq (1+t\,v)\,u_k$
    satisfies $\tilde u_{k,t}>0$ in $M$ and
    \begin{equation}\label{eq:PerturbedSpectral}
        \begin{cases}
            -2\Delta \tilde u_{k,t} + \Lric\, \tilde u_{k,t} > 0 
            & \text{in $M\setminus\big(E_k\cup B_{r_1}(q)\big)$},\\[2pt]
            -2\Delta \tilde u_{k,t} + \Lric\, \tilde u_{k,t} \ge \mu_k \tilde u_{k,t}  & \text{in $\phi_p^{-1}([-2,2])\setminus\big(E_k\cup B_{r_1}(q)\big)$}, \\[2pt]
            \partial_\nu \log \tilde u_{k,t} < \partial_\nu \log u_k & \text{along $\Sigma_k\cap \{v<0\}$}.
        \end{cases}
    \end{equation}
\end{enumerate}
Note that $\tilde u_{k,t}=u_k$ outside $B_{r_2}(q)$, and that $v$, hence $\tilde u_{k,t}$, also depends on $q$, $r_1$ and $r_2$; we omit this dependence from the notation.

We prove the above claim by a strategy similar to \cite[Lemma~3.3]{HongWang25}. If $\rho_0>0$ is small enough, we can choose Fermi coordinates on $B_{4\rho_0}(p)$ centered at $p$ in such a way that we can identify $p$ with the origin in $\R^3$, $B_{4\rho_0}(p) \setminus \Omega_p$ is identified with a subset of $\{x_1 \ge 0\}$ and $\Sigma_p \cap B_{4\rho_0}(p) \subset \{x_1=0\}$, and the metric $g$ at $0$ is the identity. For any $0<r_1<r_2/2 <\rho_0$ and $q \in M\setminus \Omega_p$ with $r_1 < \dist(q, \Sigma_p)$ and $\dist(p,q) < r_2/2$, notice that $B_{r_2}(q) \Subset B_{4\rho_0}(p)$, and we define the function
\[
    d_q(\cdot) \coloneqq \dist_{g_e}(q,\cdot) \qquad \text{on $B_{4\rho_0}(p)$,}
\]
where $\dist_{g_e}$ is the Euclidean distance in these coordinates.

Up to decreasing $\rho_0$, we may assume that $\frac12 g_e\le g\le2g_e$ on $B_{4\rho_0}(p)$, and
\begin{equation}\label{eq:Comparable}
    \tfrac{1}{\sqrt2}\,\dist_{g_e}(x,y)\le\dist(x,y)\le\sqrt2\,\dist_{g_e}(x,y), \qquad\text{for $x,y\in B_{4\rho_0}(p)$}.
\end{equation}
In particular $|\nabla d_q|^2\ge\frac12$ on $B_{4\rho_0}(p)\setminus\{q\}$ (here and below $|\cdot|=|\cdot|_g$ denotes norm with respect to the metric tensor $g$). We set $R_1\coloneqq r_1/\sqrt2$ and $R_2\coloneqq r_2/\sqrt2$, so that, by \eqref{eq:Comparable}, we have
\begin{equation}\label{eq:Inclusions}
    \{d_q<R_1\}\subset B_{r_1}(q), \qquad B_{r_2/2}(q)\subset\{d_q<R_2\}\subset B_{r_2}(q) .
\end{equation}
Since the coordinate $x_1$ coincides with the signed distance from $\Sigma_p$ in $B_{4\rho_0}(p)$, we have $x_1(q)=\dist(q,\Sigma_p)>r_1$, hence $d_q>r_1>R_1$ on $\Sigma_p$. In particular, since $p\in\Sigma_p\cap B_{r_2/2}(q)$, we have $R_1<d_q(p)<R_2$.

Let $A_q \coloneqq \{ R_1 \le d_q \le R_2\}$. Since $u_k \to u_0$ in $C^{2,\alpha}(A_q)$ and $u_0>0$, there exists $B > 0$ such that
\begin{equation}\label{eq:ConstantB}
    |\Delta d_q|+2\,|\nabla d_q|\,|\nabla\log u_k|\le B/2 \qquad\text{in $A_q$,}
\end{equation}
for $k$ large.
Let $\psi(\tau)\coloneqq e^{-1/(R_2-\tau)}$ for $\tau<R_2$ and $\psi(\tau)\coloneqq0$ otherwise, let $\eta\in C^\infty(\R)$ with $0\le\eta\le1$, $\eta=0$ on $(-\infty,R_1/4]$ and $\eta=1$ on $[R_1/2,+\infty)$, and set
\[
    \varphi(\tau)\coloneqq\int_\tau^{+\infty}e^{-B\sigma}\eta(\sigma)\psi(\sigma)\de\sigma, \qquad v\coloneqq-\varphi\circ d_q ,
\]
with $v\coloneqq0$ outside of the chart. Notice that $\varphi$ is constant on $(-\infty,R_1/4]$, positive on $(-\infty,R_2)$ and zero on $[R_2,+\infty)$. Moreover, $\varphi$ satisfies
\begin{equation}\label{eq:PropertiesPhi}
    \varphi'(\tau)=-e^{-B\tau}\psi(\tau)<0, \qquad \varphi''(\tau)+B\varphi'(\tau)=\frac{e^{-B\tau}\psi(\tau)}{(R_2-\tau)^2}>0 
    \qquad\quad 
    \text{on $[R_1/2,R_2)$.}
\end{equation}
Moreover we have $v\in C^\infty_c(M)$, $v\le0$ and $\{v<0\}=\{d_q<R_2\}$, so the first three conditions in \eqref{eq:FunctionV} follow from \eqref{eq:Inclusions}.

Since $d_q>R_1$ on $\Sigma_p$ and $\Sigma_k\to\Sigma_p$ in $C^{2,\alpha}_{\rm loc}$, for $k$ large we have $\Sigma_k\cap\{d_q\le R_1\}=\emptyset$, hence on $\Sigma_k\cap\{v<0\}$ we have $\partial_\nu v=-\varphi'(d_q)\,\partial_\nu d_q$ with $-\varphi'(d_q)>0$. Notice that the outward normal to $\Omega_p$ along $\Sigma_p$ is $\partial/\partial x_1$, so for $x\in\Sigma_p$ with $d_q(x)\le R_2$ we have
\[
    \frac{\partial d_q}{\partial x_1}(x)=\frac{x_1-x_1(q)}{d_q(x)}=-\frac{x_1(q)}{d_q(x)}\le-\frac{r_1}{R_2}<0 .
\]
By the $C^{2,\alpha}_{\rm loc}$ convergence of $\Sigma_k$ to $\Sigma_p$ and the continuity of $\nabla d_q$ on $A_q$, we get $\partial_\nu d_q<0$ on $\Sigma_k\cap\{v<0\}$ for $k$ large, proving the last condition in \eqref{eq:FunctionV}.

Now let $t_0\coloneqq1/(2\varphi(0))$, so that $1+tv\ge\frac12$ and $\tilde u_{k,t}>0$ for $t\in(0,t_0)$. A direct computation gives
\begin{equation}\label{eq:LPerturbed}
    -2\Delta\tilde u_{k,t}+\Lric\,\tilde u_{k,t}=(1+tv)\big(-2\Delta u_k+\Lric u_k\big)+t\,u_k\,\zeta_k,
\end{equation}
where
\[
    \zeta_k\coloneqq-2\Delta v-4\langle\nabla v,\nabla\log u_k\rangle.
\]
Inside $A_q$, using \eqref{eq:ConstantB}, $|\nabla d_q|^2\ge\frac12$ and \eqref{eq:PropertiesPhi}, we find
\[
    \zeta_k=2\varphi''(d_q)\,|\nabla d_q|^2+2\varphi'(d_q)\big(\Delta d_q+2\langle\nabla d_q,\nabla\log u_k\rangle\big)\ge(\varphi''+B\varphi')(d_q)\ge0 .
\]
Moreover, $\zeta_k=0$ in $\{d_q\ge R_2\}$. Since $M\setminus B_{r_1}(q)\subset\{d_q\ge R_1\}$ by \eqref{eq:Inclusions}, we get $\zeta_k\ge0$ in $M\setminus B_{r_1}(q)$. As $-2\Delta u_k+\Lric u_k>0$ outside $B_{r_k}(p)$, \eqref{eq:LPerturbed} gives the first inequality in \eqref{eq:PerturbedSpectral} in $M\setminus\big(E_k\cup B_{r_1}(q)\cup B_{r_k}(p)\big)$.

Now define $\kappa\coloneqq(R_2-d_q(p))/2>0$ and $c\coloneqq\min_{[R_1,R_2-\kappa]}(\varphi''+B\varphi')>0$. Since $R_1<d_q(p)<R_2$, for $k$ large we have $B_{2 r_k}(p)\subset\{R_1<d_q<R_2-\kappa\}$, hence $\zeta_k\ge c$ in $B_{2r_k}(p)$ and, since $0<1+tv\le1$, we find
\[
-2 \tilde u_{k,t}^{-1} \Delta\tilde u_{k,t}+\Lric \overset{\eqref{eq:EstimatesUk}, \eqref{eq:LPerturbed}}{\ge} - \delta_k + \frac{t \zeta_k}{1+tv} \ge (tc- \delta_k)
\qquad\text{in $B_{2r_k}(p)$},
\]
 and the right hand side is $\ge \mu_k$ whenever $t \ge (\mu_k+\delta_k)/c$. Since $\zeta_k \ge 0 $ on $M \setminus B_{r_1}(q)$, combining \eqref{eq:EstimatesUk} and \eqref{eq:LPerturbed} again, we see that $-2 \tilde u_{k,t}^{-1} \Delta\tilde u_{k,t}+\Lric \ge \mu_k$ on $\phi_p^{-1}([-2,2]) \setminus B_{r_1}(q)$ and $-2\Delta \tilde u_{k,t} + \Lric\, \tilde u_{k,t} > 0 $ on $M\setminus\big(E_k\cup B_{r_1}(q)\big)$. Setting $C\coloneqq1/c$, we see that choosing $k_0$ large enough we ensure $t_0> C(\mu_k+\delta_k)$, hence the first and second conditions in \eqref{eq:PerturbedSpectral} follow for every $k\ge k_0$ and $t \in (C(\mu_k+\delta_k), t_0) \neq\emptyset$.\\
Finally, along $\Sigma_k\cap\{v<0\}$, by \ref{it:FunctionV} we have
\[
    \partial_\nu\log\tilde u_{k,t}=\partial_\nu\log u_k+\frac{t\,\partial_\nu v}{1+tv}<\partial_\nu\log u_k ,
\]
which completes the proof of the first step.

\medskip
\textbf{Step 2.} Let $q,r_1,r_2$ be admissible choices in \textbf{Step 1}, hence let $k\ge k_0$ and $t \in (C(\mu_k+\delta_k), t_0)$, for $k_0, t_0, C$ given by \textbf{Step 1}. Let $\tilde u_{k,t}$ be given by \ref{it:Perturbation}. We claim that the following holds.
\begin{enumerate}[label={\color{newblue}(2\alph*)}]
    \item \label{it:PBostacolo} There exists a nonempty open minimizer $\tilde E_{k,t}$ of class $C^{2,\alpha}_{\rm loc}$ to the obstacle problem
\begin{equation}\label{eq:PBconOstacolo}
    \inf \bigg\{
    \int_{\partial^* \Omega} \tilde u_{k,t}^2 - \int (\chi_\Omega - \chi_{\Omega_{0,p}}) h_k \tilde u_{k,t}^2 
    \st 
    \Omega \Delta \Omega_{0,p} \Subset \phi_p^{-1}((-1/\eps_k, 1/\eps_k)), \,\,
    E_k \subset \Omega
    \bigg\},
\end{equation}
such that 
\begin{equation}\label{eq:intersectionwithqball}
    \partial \tilde E_{k,t} \cap B_{r_1}(q) \neq\emptyset.
\end{equation}

    \item \label{item2b} There exists a sequence $(k_m,t_m)$, with $k_m \to \infty$ and $t_m \to 0$, such that $\tilde E_{k_m,t_m}$ converges to a set $\tilde E$ of class $C^{2,\alpha}_{\rm loc}$ that contains $\Omega_p$, where the convergence holds in $L^1_{\mathrm{loc}}(M)$ and in $C^{2,\alpha}_{\mathrm{loc}}(M \setminus \overline{\Omega_p})$.\\
    Moreover, the set $\tilde E$ minimizes the weighted perimeter
    \[
    \Omega \mapsto \int_{\partial^* \Omega} u_0^2,
    \]
    with respect to compact perturbations (without any obstacle constraint), and
    \begin{equation}\label{eq:intersectiontildeE}
    \partial \tilde E \cap \overline{B}_{r_1}(q) \neq\emptyset.
    \end{equation}

    \item \label{item:2c} Relabeling the set $\tilde E$ in \ref{item2b} into $\tilde E_{r_1,q}$, there exists a sequence $(r_{1,m})$ with $r_{1,m} \to 0$ such that $\tilde E_{r_{1,m},q}$ converges in $C^{2,\alpha}_{\rm loc}(M)$ to a set $\tilde E_{q}$ of class $C^{2,\alpha}_{\rm loc}$. Let $\tilde \Sigma_q$ be a connected component of $\partial \tilde E_q$ that contains $q$. Then $u_0$ and $\partial_\nu u_0$ are constant on $\tilde \Sigma_q$, and
    \begin{equation}\label{eq:rigidityofsigmatilde}
        \Lric = \Ric(\nu,\nu), \quad
    B_{\tilde E_q} = \frac12 H_{\tilde E_q} g = - \partial_\nu (\log u_0) g 
    \qquad \text{on $\tilde \Sigma_q$.}
    \end{equation}
    
    \item \label{item:2d} For every sequence $q_m\in M\setminus\overline{\Omega_p}$ with $q_m\to p$, up to subsequences, $\tilde \Sigma_{q_m}$ converges in $C^{2,\alpha}_{\mathrm{loc}}$ to a disjoint union $S_p$ of embedded surfaces such that $\Sigma_p \subset S_p$.
\end{enumerate}

Existence of a minimizer $\tilde E_{k,t}$ in \eqref{eq:PBconOstacolo} among sets of finite perimeter follows by a standard direct method as in \textbf{Step 1}. By classical regularity theory for the obstacle problem, it follows that $\tilde E_{k,t}$ has an open representative of class $C^{1,1}_{\rm loc}$ (it is possible, e.g., to adapt the argument leading to \cite[Theorem 6.15]{MondinoSpadaro17}). 

Computing the first variation of $\tilde E_{k,t}$ with respect to variations preserving the obstacle constraint $E_k \subset \tilde E_{k,t}$ implies that along $\partial \tilde E_{k,t}$ there holds the Euler--Lagrange inequality
\begin{equation}\label{eq:variation1}
     H_{\tilde E_{k,t}} \ge  h_k - 2 \partial_{\nu} \log \tilde u_{k,t},
\end{equation}
pointwise $\mathcal H^2$-a.e. on $\partial \tilde E_{k,t}$. On the other hand, since $\partial_\nu \log \tilde u_{k,t}\le \partial_\nu \log u_k$ along $\partial E_k$, we also have that
\begin{equation}\label{eq:variation2}
    H_{E_k}\le h_k - 2 \partial_{\nu} \log \tilde u_{k,t} ,
\end{equation}
pointwise on $\partial E_k$. Therefore, a standard application of the maximum principle implies that a connected component of $\partial \tilde E_{k,t}$ and a connected component of $\partial E_k$ are either disjoint or coincide.\\
Indeed, passing to a normal chart at a touching point, one can locally parametrize $\partial E_k$ (resp., $\partial \tilde E_{k,t})$ by a function $f$ of class $C^{2,\alpha}$ (resp., $g$ of class $C^{1,1}$). By the obstacle constraint, we can arrange that $g\ge f$. Now, since $h_k$ is smooth and $\tilde u_{k,t} \in C^{2,\alpha}_{\rm loc}(M)$, using \eqref{eq:variation1} and \eqref{eq:variation2} it can be seen that the nonnegative function $w:=g-f$ is a strong supersolution of a uniformly elliptic linear PDE with bounded coefficients (in the sense of \cite[Chapter 9]{GilbartTrudinger01}). Hence \cite[Theorem 9.22]{GilbartTrudinger01} implies that $w\equiv 0$. 

In particular, recalling \cref{lem:Regularity}, it follows that $\tilde E_{k,t}$ is of class $C^{2,\alpha}_{\rm loc}$, and each connected component of $\partial \tilde E_{k,t}$ either coincides with a component of $\partial E_k$, in which case that component is a stable critical point for the problem \eqref{eq:MuBubbleProblem1}, or it is disjoint from $\partial E_k$, in which case it satisfies the equality in \eqref{eq:variation1} and it enjoys a classical nonnegative second variation inequality for the functional in \eqref{eq:PBconOstacolo}. Notice that $\Sigma_k \not\subset \partial \tilde E_{k,t}$, for otherwise the third condition in \eqref{eq:PerturbedSpectral} gives a contradiction with \eqref{eq:variation1}. Moreover, there exists at least one boundary component of $\partial \tilde E_{k,t}$ not contained in $\partial E_k$. Indeed, otherwise, $\partial \tilde E_{k,t} \subset \partial E_k \setminus (\Sigma_k \cup B_{r_2}(q))$, and repeating the computations in the proof of \cref{lem:GenerateMinimizerThroughPoint} with $\tilde E_{k,t}$ in place of $E_k$ would lead to a contradiction. Therefore, exploiting the second variation formula for a component of $\partial \tilde E_{k,t} \setminus \partial E_k$, we can repeat verbatim the argument in the proof of \cref{lem:GenerateMinimizerThroughPoint} integrating over such component and exploiting the first two conditions in \eqref{eq:PerturbedSpectral}, leading to \eqref{eq:intersectionwithqball}. This proves \ref{it:PBostacolo}.

By precompactness of sets of finite perimeter and a diagonal argument, we can choose sequences $k_m\to\infty, t_m\searrow0$ such that $\tilde E_{k_m,t_m}$ converges in $L^1_{\mathrm{loc}}$ to a set of finite perimeter $\tilde E$. Since $E_{k_m}$ converges to $\Omega_p$ in $C^{2,\alpha}$, it is standard to check that $\tilde E$ is a minimizer of the obstacle problem
\[
    \Omega \mapsto \int_{\partial^* \Omega} u_0^2, \qquad \Omega_p \subset \Omega,
\]
with respect to compact perturbations. Now let $F \subset M$ be a set of locally finite perimeter such that $F \Delta \tilde E \subset U \subset M$, where $U$ is open and precompact. Notice that $F \cup \Omega_p$ is an admissible competitor for $\tilde E$ in the above minimization problem, indeed $\Omega_p \subset \tilde E$, hence $(F\cup \Omega_p) \Delta \tilde E \subset F \Delta \tilde E \subset U$. Since $\Omega_p$ is a minimizer of the same functional with respect to compact perturbations, since $\Omega_p \Delta (F \cap \Omega_p) =\Omega_p \setminus F \subset \tilde E \setminus F \subset F \Delta \tilde E \subset U$, we have that
\[
    \int_{\partial^* \tilde E \cap U}u_0^2 \le \int_{\partial^* (F \cup \Omega_p)  \cap U}u_0^2 
    \le \int_{\partial^* F \cap U}u_0^2+\underbrace{\int_{\partial^* \Omega_p \cap U}u_0^2 - \int_{\partial^* (F \cap \Omega_p) \cap U}u_0^2}_{\le 0} \leq \int_{\partial^* F \cap U}u_0^2.
\]
Therefore $\tilde E$ is an unconstrained minimizer of the weighted perimeter, hence it is of class $C^{2,\alpha}_{\rm loc}$ by \cref{lem:Regularity}. We can then apply the second part of \cref{lem:Regularity} on $M \setminus \overline{\Omega_p}$ to conclude that the convergence of $\tilde E_{k_m,t_m}$ to $\tilde E$ holds in $C^{2,\alpha}_{\mathrm{loc}}(M \setminus \overline{\Omega_p})$. In fact, applying the maximum principle as above, it follows that boundary components of $\partial \tilde E$ are either contained in $\partial \Omega_p$ or disjoint from $\partial \Omega_p$; hence we can say that components of $\partial \tilde E_{k_m,t_m}$ that intersect $B_{r_1}(q)$, for any $m$, converge in $C^{2,\alpha}_{\rm loc}(M)$. Hence \eqref{eq:intersectiontildeE} also follows, completing \ref{item2b}.

In particular, we can apply \cref{lemma:RigidityOfTheLimit} on the sequence $\tilde u_{k_m,t_m}$ and on a sequence $\tilde \Sigma_{k_m, t_m}$ of connected components of $\partial \tilde E_{k_m,t_m}$ that intersect $B_{r_1}(q)$ for any $m$. Indeed, by construction of $\tilde u_{k_m,t_m}$ we have
\[
\begin{split}
    \int_{\tilde \Sigma_{k_m,t_m}} & (-2\tilde u_{k_m,t_m}^{-1}\Delta \tilde u_{k_m,t_m} +\Lric)^- 
    \overset{\eqref{eq:PerturbedSpectral}, \eqref{eq:LPerturbed}}{\le} 
    \int_{\tilde \Sigma_{k_m,t_m} \cap B_{r_1}(q)} \left( -2 u_{k_m}^{-1} \Delta u_{k_m} + \Lric + \frac{t_m \zeta_{k_m}}{1+t_m v}\right)^-
    \\&
    \overset{\eqref{eq:EstimatesUk}}{\le}  \int_{\tilde \Sigma_{k_m,t_m} \cap B_{r_1}(q)} \frac{t_m |\zeta_{k_m}|}{1+t_m v} \quad \xlongrightarrow[m\to\infty]{} 0,
\end{split}   
\]
as $\zeta_{k_m}$ is uniformly bounded by construction, and $\tilde \Sigma_{k_m,t_m}$ converges in $C^{2,\alpha}$ in $B_{r_1}(q)$. Requirements \eqref{eq:OtherConditions} are therefore satisfied. Up to a further subsequence, $\tilde \Sigma_{k_m,t_m}$ converges in $C^{2,\alpha}_{\rm loc}(M)$ to a union $S_{r_1,q}$ of connected components of $\partial \tilde E_{r_1,q}$, where $\tilde E_{r_1, q} := \tilde E$, and $S_{r_1,q}\cap \overline{B}_{r_1}(q)\neq\emptyset$. Hence \cref{lemma:RigidityOfTheLimit} implies that $u_0$ and $\partial_\nu u_0$ are constant on every connected component of $S_{r_1,q}$, and
\[
        \Lric = \Ric(\nu,\nu), \quad
    B_{\tilde E_{r_1,q}} = \frac12 H_{\tilde E_{r_1,q}} g = - \partial_\nu (\log u_0) g 
    \qquad \text{on $S_{r_1,q}$.}
\]
Replacing $r_1$ with $r_{1,m}\searrow0$, the sets $\tilde E_{r_{1,m},q}$ converge in $C^{2,\alpha}_{\rm loc}(M)$ to $\tilde E_q$, and, up to subsequences, the surfaces $S_{r_{1,m},q}$ converge to a union of connected components of $\partial\tilde E_q$ that contains $q$, hence contains $\tilde\Sigma_q$. Since the above identities are stable under $C^{2,\alpha}_{\rm loc}$ convergence, \ref{item:2c} follows.

Let now $q_m \in M \setminus \overline{\Omega_p}$ with $q_m\to p$. Up to subsequences, the sets $\tilde E_{q_m}$ given by \ref{item:2c} converge to a weighted perimeter minimizer $\tilde E_\infty$ in $C^{2,\alpha}_{\mathrm{loc}}(M)$, and $\Omega_p \subset \tilde E_\infty$. Moreover, $\tilde \Sigma_{q_m}$ converges in $C^{2,\alpha}_{\rm loc}$ to a union $S_p$ of connected components of $\partial \tilde E_\infty$, touching $\Sigma_p$ at $p$. We can therefore apply the maximum principle again to conclude that $\Sigma_p \subset S_p$. This completes \ref{item:2d}.

\medskip
\textbf{Step 3.} We claim that there holds
\begin{equation}
    K_{\Sigma_p} = (\partial_\nu \log u_0)^2 - \frac12 \Ric(\nu,\nu) + \Ric(e,e) 
    \qquad \text{along $ \Sigma_p$,}
\end{equation}
for any unit tangent vector $e$ along $\Sigma_p$, where $K_{\Sigma_p}$ denotes the Gaussian curvature of $\Sigma_p$.

\smallskip

Notice that, by the Euler--Lagrange equation satisfied by the mean curvature, $\Sigma_p$ and surfaces $\tilde \Sigma_q$ as in \ref{item:2c} are of class $C^{3,\alpha}_{\rm loc}$. Hence, for $\tilde \Sigma_{q_m}$ as in \ref{item:2d}, by a diagonal argument and without renaming the sequence, we can find an exhaustion by precompact open sets $(U_m)$ of $\Sigma_p$ and functions $\varphi_m\in C^{2,\alpha}(U_m)$ with $\|\varphi_m\|_{C^{2,\alpha}(U_m)} \to 0$ such that 
\[
\{\exp_x(\varphi_m(x)\nu(x))\;|\; x \in U_m\} \subset \tilde \Sigma_{q_m},
\]
where $\nu$ is the unit outward normal to $\Omega_p$ along $\Sigma_p$.
Notice that $\varphi_m > 0$ on $U_m$. Assuming without loss of generality that $p \in U_m$ for every $m$, we define 
\[
    \varepsilon_m \coloneqq \varphi_m(p) > 0, \qquad \tilde \varphi_m(x) \coloneqq \frac{\varphi_m(x)}{\varepsilon_m}.
\]
For any $\psi \in C^2(\Sigma_p)$, define $\mathcal{M}[\psi](x)$ to be the function $H+2\partial_\nu \log u_0$ computed on the normal graph $\{\exp_y(\psi(y)\nu(y))\}$ at the point $\exp_x(\psi(x)\nu(x))$. By \eqref{eq:SliceRigidity1} and \eqref{eq:rigidityofsigmatilde}, we know that $\mathcal{M}[0] \equiv 0$ and $\mathcal{M}[\varphi_m] \equiv 0$ on $U_m$. Therefore
\begin{equation}\label{eq:zaw}
        0 = \mathcal{M}[\varphi_m]-\mathcal{M}[0] = L_m \varphi_m, \qquad L_m \varphi_m\coloneqq \int_0^1 \frac{\d}{\d t}\mathcal{M}[t\varphi_m] \de t,
\end{equation}
and $L_m$ is a linear second order elliptic operator which, since $\|\varphi_m\|_{C^{2,\alpha}(U_m)} \to 0$, is uniformly elliptic with coefficients bounded in $C^\alpha(K)$ uniformly in $m$, on any compact set $K\Subset \Sigma_p$. As $L_m \tilde \varphi_m=0$, $\tilde \varphi_m > 0$ and $\tilde\varphi_m(p)=1$, the Harnack inequality (see, e.g., \cite[Theorem 8.20]{GilbartTrudinger01}) gives $\sup_K \tilde \varphi_m \le C_K \tilde \varphi_m(p) = C_K$ for $m$ large enough on any compact connected $K \subset \Sigma_p$ containing $p$. Hence interior Schauder estimates imply $\|\tilde \varphi_m\|_{C^{2,\alpha}(K)} \le C_K$ for $m$ large enough. By Ascoli--Arzelà and a diagonal argument, up to subsequences we get that $\tilde \varphi_m \to \tilde \varphi$ in $C^{2}_{\mathrm{loc}}(\Sigma_p)$, with $\tilde \varphi \ge 0$ and $\tilde \varphi(p)=1$. Moreover, passing to the limit the equation $L_m \tilde\varphi_m=0$ we find that $\tilde\varphi$ solves
\[
    L_0 \tilde \varphi = 0 \quad \text{ on }\Sigma_p,
\]
for some linear second order elliptic operator $L_0$. Hence the Harnack inequality implies that $\tilde \varphi > 0$ on $\Sigma_p$. We now compute $L_0 \tilde\varphi$, in combination with the rigid equations we already know on $\Sigma_p$. 

Let
\[
    \Psi_s^{(m)}(x) = \exp_x(s \tilde \varphi_m (x)\nu(x)) \qquad s \ge 0 \text{ small},
    \qquad W_s^{(m)} : = \Psi_s^{(m)}(\Sigma_p),
\]
\[
\Psi_s^{\infty}(x) = \exp_x(s \tilde \varphi (x)\nu(x)) \qquad s \ge 0 \text{ small},
    \qquad W_s^{\infty} : = \Psi_s^{\infty}(\Sigma_p).
\]
Observe that $W_{\eps_m}^{(m)}\subset \tilde\Sigma_{q_m}$. Moreover, changing variables $s = \eps_m t$ in the integral in \eqref{eq:zaw} we have
\[
L_m \tilde\varphi_m (x) = \frac{1}{\eps_m} \int_0^{\eps_m} \frac{\d}{\d s} \left( H_s^{(m)} + 2 \Braket{\nabla \log u_0, \nu_s^{(m)}} \right) \de s,
\]
where $\nu_s^{(m)}$ is the unit normal vector to $W_s^{(m)}$ that extends the normal $\nu$ on $\Sigma_p$, and $H_s^{(m)}$ is the mean curvature of $W_s^{(m)}$ at $\Psi_s^{(m)}(x)$ in direction $-\nu_s^{(m)}$. Adopting the analogous symbols for quantities on $W_s^\infty$, taking the limit as $m\to \infty$ we find
\[
\begin{split}
L_0 \tilde\varphi &= \frac{\d}{\d s} \left( H_s^{\infty} + 2 \Braket{\nabla \log u_0, \nu_s^{\infty}} \right) \bigg|_0 \\
&=  - \Delta_{\Sigma_p} \tilde\varphi - (|B_{\Omega_p}|^2 + \Ric (\nu,\nu) ) \tilde\varphi +2\nabla^2 \log u_0 ( \tilde\varphi\nu, \nu)+2\Braket{ \nabla \log u_0, \frac{D}{\d s} \nu_s^\infty} \\
&=  - \Delta_{\Sigma_p} \tilde\varphi - (|B_{\Omega_p}|^2 + \Ric (\nu,\nu) ) \tilde\varphi +2 \tilde\varphi [u_0^{-1}  (\Delta_M u_0-\underbrace{\Delta_{\Sigma_p} u_0}_{=0}-H_{\Omega_p}\partial_\nu u_0) -(\partial_\nu \log u_0)^2]\\
    &\overset{\eqref{eq:SliceRigidity1}}{=} - \Delta_{\Sigma_p} \tilde\varphi - (|B_{\Omega_p}|^2 + \Ric (\nu,\nu) ) \tilde\varphi +2 \tilde\varphi\left[\frac12 \Ric(\nu,\nu) + \frac12 |B_{\Omega_p}|^2\right]\\
    &= - \Delta_{\Sigma_p} \tilde\varphi ,
\end{split}
\]
where $\frac{D}{\d s} \nu_s^\infty$ is the covariant derivative of $\nu_s^\infty$ along $s \mapsto \Psi_s^\infty(x)$, and we used that $\nabla \log u_0$ has no tangential component along $\Sigma_p$. Hence $\tilde\varphi$ is harmonic.
Since $\Sigma_p$ has finite area, it is parabolic, therefore we conclude that
\begin{equation}\label{eq:Phitildefa1}
    \tilde \varphi \equiv \tilde\varphi(p)= 1.
\end{equation}

We now exploit the total umbilicity of $\tilde \Sigma_{q_m}$. Fix local coordinates on $\Sigma_p$ at some point $x$ and define $X_i \coloneqq \d\Psi_s^{(m)}(\partial_i)$,  $N \coloneqq \d\Psi_s^{(m)}(\partial_s)$. We represent metric tensor, second fundamental form and mean curvature of $W_s^{(m)}$ with respect to such coordinates as
\[
    g_{ij}^{(m)}(s) \coloneqq \langle X_i, X_j\rangle, \qquad 
    b_{ij}^{(m)}(s) \coloneqq -\langle \nu_s^{(m)},\nabla_{X_i}X_j\rangle, 
    \qquad H^{(m)}_s \coloneqq (g^{(m)})^{ij}\,  b_{ij}^{(m)}.
\]
Set
\[
    D_{ij}^{(m)}(s) \coloneqq b_{ij}^{(m)}(s)-\frac12 H_s^{(m)}\, g_{ij}^{(m)}(s).
\]
We adopt analogous symbols for quantities on $W_s^\infty$.
By \eqref{eq:rigidityofsigmatilde}, we have that $D_{ij}^{(m)}(\eps_m)=D_{ij}^{(m)}(0)=0$. Writing $0 = \int_0^{\eps_m} \frac{\d}{\d s}D_{ij}^{(m)}(s) \de s $, dividing by $\eps_m$ and taking the limit, we now obtain
\[
\begin{split}
    0 &= \frac{\d}{\d s} D_{ij}^{\infty}(s) \bigg|_0 \\& 
    = -(\nabla^{\Sigma_p})^2 \tilde\varphi (\partial_i,\partial_j) + B_{\Omega_p}(\partial_i, \partial_k) (g_{\Sigma_p})^{kl} B_{\Omega_p}(\partial_l, \partial_j) \tilde\varphi - R(\partial_i, \nu, \nu, \partial_j) \tilde\varphi +\\
    &\qquad- \frac12 \Big[ - \Delta_{\Sigma_p} \tilde\varphi - (|B_{\Omega_p}|^2 + \Ric (\nu,\nu) ) \tilde\varphi\Big] \,( g_{\Sigma_p})_{ij}
    - H_{\Omega_p} \tilde\varphi \, B_{\Omega_p}(\partial_i, \partial_j) \\
    &\overset{\eqref{eq:Phitildefa1}, \eqref{eq:SliceRigidity1}}{=}  - R(\partial_i, \nu, \nu, \partial_j) +\frac12 \Ric (\nu,\nu) (g_{\Sigma_p})_{ij}, 
\end{split}
\]
that is
\begin{equation}\label{eq:equationfortracelessriemann}
    R(X,\nu,\nu,Y) = \frac{1}{2}\Ric(\nu,\nu)g(X,Y),
\end{equation}
for any tangent vectors $X,Y$ on $\Sigma_p$.
Let $\{e_1,e_2\}$ be a local orthonormal frame of $T\Sigma_p$. By $\eqref{eq:equationfortracelessriemann}$, we know that $\mathrm{Sect}_M(e_1 \wedge\nu)=\mathrm{Sect}_M(e_2\wedge\nu)=\frac12\Ric(\nu,\nu)$. Therefore $\Ric_M(e_1,e_1)=\Ric_M(e_2,e_2)$ and $\Ric_M(e_1,e_2)=0$. In particular, $\Ric_M(e,e)$ does not depend on the unit vector $e \in T\Sigma_p$. Finally, using the traced Gauss equation for the Ricci curvature and using again that $B_{\Omega_p}=-(\partial_\nu \log u_0)g$, we obtain that
\[
\begin{split}
    K_{\Sigma_p} &= \Ric_{\Sigma_p}(e_1,e_1) \\&= \Ric_M(e_1,e_1) - {\rm Sect}_M(e_1\wedge \nu)  + H_{\Omega_p} B_{\Omega_p}(e_1,e_1) - (B_{\Omega_p}(e_1,e_1))^2 -(B_{\Omega_p}(e_1,e_2))^2  \\
    &= \Ric_M(e,e)-\frac12\Ric(\nu,\nu) + 2 (\partial_\nu \log u_0)^2 -  (\partial_\nu \log u_0)^2 .
\end{split}
\]
\end{proof}

\subsection{Construction of the foliation}

\begin{proposition}\label{prop:LocalWarpedProduct}
Let $p \in M$ and let $\Sigma_p$ be given by \cref{prop:ExistenceNiceSurfaces}. Then there exist $a_p < 0 < b_p$ and an open neighborhood $U_p$ of $\Sigma_p$ such that the normal exponential map $\Phi(s,x)\coloneqq \exp_x(s\nu(x))$ induces an isometry 
\[
 \Phi: \left((a_p, b_p) \times \Sigma_p , \d s^2 + f_p(s)^2 g_{\Sigma_p}\right) \longrightarrow (U_p,\res{g}_{U_p}),
\]
and $u_0$ is constant on $\Phi(s,\Sigma_p)$ for any $s \in (a_p,b_p)$, where the function $f_p : (a_p,b_p) \to \R^+$ is defined as 
\begin{equation*}
    f_p(s) = \frac{u_0(p)}{u_0(\Phi(s,p))}, \qquad\text{ for every }s \in (a_p,b_p).
\end{equation*}
\end{proposition}

\begin{proof}
Denote by $Z:=\{ \nabla u_0 =0\}$ the critical set of $u_0$, and let $A:= M\setminus Z$. We split the proof into several steps. We first notice that we can directly prove Theorem \ref{thm:MainSplitting} if there exists $p \in Z$ that is an accumulation point of $Z \setminus \Sigma_p$. We then deal with points in the regular set and points $p \in Z$ that are isolated in $(Z \setminus \Sigma_p) \cup \{p\}$. 
\par\medskip
\noindent\textbf{Step 1.} \emph{If there exists $p \in Z$ that is an accumulation point of $Z \setminus \Sigma_p$, then Theorem \ref{thm:MainSplitting} follows.}\par
We show that $\nabla^2 u_0 \equiv 0$ on $\Sigma_p$, which will force $\Sigma_p$ to be compact. Since $\nabla u_0 \equiv 0$ on $\Sigma_p$, differentiating along $\Sigma_p$ gives
\[
    \nabla^2u_0(X,\cdot) = 0\quad \text{ for }X\text{ tangent to }\Sigma_p,
\]
so it is enough to show that $\nabla^2u_0(\nu,\nu)=0$. Let $q_m \in Z \setminus \overline{\Omega_p}$ with $q_m \to p$, and let $\tilde \Sigma_{q_m}$ be as in item (4) of  \cref{prop:ExistenceNiceSurfaces}, that, up to subsequences, converge in $C^{2,\alpha}_{\mathrm{loc}}(M)$ to a disjoint union of embedded surfaces that contains $\Sigma_p$. Since $q_m \in Z$ and $|\nabla u_0|$ is constant on $\tilde \Sigma_{q_m}$, we have that $\tilde \Sigma_{q_m} \subset Z$. Fix $q \in \Sigma_p$ and let $\gamma(r)\coloneqq\exp_{q}(r\nu)$. By the $C^{2,\alpha}_{\mathrm{loc}}$ convergence, the curve $\gamma$ meets $\tilde \Sigma_{q_m}$ at some $\gamma(r_m)$, with $r_m \to 0$. Since $\nabla u_0$ vanishes at $q$ and at $\gamma(r_m)$, the function $v(r)\coloneqq u_0(\gamma(r))$ satisfies $v'(0)=v'(r_m)=0$, hence
\[
    \nabla^2 u_0(\nu,\nu)(q)=v''(0)=\lim_{m \to +\infty}\frac{v'(r_m)-v'(0)}{r_m}=0.
\]
Thus $\nabla^2 u_0 \equiv 0$ on $\Sigma_p$. In particular $\Delta_M u_0\equiv 0$ on $\Sigma_p$ and the spectral condition gives $\Lric\ge0$ on $\Sigma_p$.  Plugging this into the equation for the Gaussian curvature in \eqref{eq:SliceRigidity2}, we get $K_{\Sigma_p} \ge 0$. Since $\Sigma_p$ is complete and has finite area, it is therefore compact. We can then apply Lemma \ref{lemma:theoremfollowsfromcompactness} and conclude that the whole $M$ is isometric to a warped product.
\par\medskip
\noindent\textbf{Step 2.} \emph{The claim of the statement holds at any point $p \in A$.} \par
If $q \in A$, the connected component of $\{ u_0=u_0(q)\}$ containing $q$ is a surface of class $C^{2,\alpha}_{\rm loc}$ by the implicit function theorem. Since $\Sigma_q$ is complete and contained in it, the two must coincide. Hence connected components of regular level sets of $u_0$ enjoy all of the properties \eqref{eq:SliceRigidity2}. \\
Let $N \coloneqq \nabla u_0/|\nabla u_0|$ on $A$. It is straightforward to notice that $\nabla_N N = 0$, since $|\nabla u_0|$ is constant on the connected components of the level sets of $u_0$ in $A$, as noticed before. So the integral curves of $N$ are geodesics. \\
Now let $\Phi(s,x) \coloneqq \exp_x(s\nu(x))$ be the normal exponential map of $\Sigma_p$, which is defined on $\R \times \Sigma_p$, since $M$ is complete. For $x \in \Sigma_p$, let $(a_p(x), b_p(x))$, with $a_p(x) < 0 < b_p(x)$, be the maximal interval containing $0$ for which $s \to \Phi(s,x)$ stays in $A$. On this interval, we have that $\partial_s \Phi = N \circ \Phi$. By the Gauss lemma, we have that
\begin{equation}\label{eq:LevelSetsFlow2}
    \d(u_0 \circ \Phi)_{(s,x)}(0,v) = |\nabla u_0| \circ \Phi(s,x) \langle N \circ \Phi(s,x), \d\Phi_{(s,x)}(0,v) \rangle = 0 \quad \text{ for every }v \in T \Sigma_p,
\end{equation}
that is $u_0 \circ \Phi$ is locally constant in $x$, as long as $\Phi$ stays in $A$. \\
We claim that $b_p$ is constant on $\Sigma_p$ (the same argument applies also to $a_p$). Fix $x_0 \in \Sigma_p$ and let $0 < \tau < b_p(x_0)$. The set 
\[
    \Sigma^\tau_p \coloneqq \left\{ x \in \Sigma_p\,\middle|\,b_p(x) > \tau\right\}
\]
is clearly open in $\Sigma_p$, since the flow domain is open. We show that it is also closed, so that $\Sigma^\tau_p = \Sigma_p$. Suppose, without loss of generality, that $\Sigma^\tau_p$ is connected (otherwise work on a connected component that contains $x_0$). For $s \in [0,\tau]$, the set $\Phi_s(\Sigma^\tau_p)$ is connected and, by \eqref{eq:LevelSetsFlow2}, it is contained in a connected component of a level of $u_0$, so $|\nabla u_0|$ is constant on it. Therefore
\begin{equation*}
    |\nabla u_0|(\Phi(s,x)) \ge m \coloneqq \min_{t \in [0,\tau]} |\nabla u_0|(\Phi(t,x_0)) > 0, \quad \text{for all }x\in\Sigma_p^\tau\text{ and }s\in[0,\tau].
\end{equation*}
Now let $y \in \overline{\Sigma_p^\tau}$ and assume by contradiction that $b_p(y)\le\tau$. By continuity, we have that $|\nabla u_0|(\Phi(b_p(y),y)) \ge m$, so in particular $\Phi(b_p(y),y) \in A$. As $A$ is open, this contradicts maximality, hence $y \in \Sigma_p^\tau$ and $\Sigma_p^\tau = \Sigma_p$. Since $x_0$ and $\tau$ are arbitrary, we get that $b_p$ is constant on $\Sigma_p$ and that $|\nabla u_0|$ is constant on each $\Phi(s,\Sigma_p)$, for every $s \in (a_p,b_p)$.\\
The map $\Phi$ is a diffeomorphism of $(a_p,b_p) \times \Sigma_p$ onto an open neighborhood of $\Sigma_p$. By the Gauss lemma, we have that
\[
    \Phi^*g = \mathrm{d}s^2+h(s),\qquad h(s) \coloneqq \Phi(s,\cdot)^*g, \qquad h(0)=g_{\Sigma_p}.
\]
By standard computations, using \eqref{eq:SliceRigidity2} and \eqref{eq:LevelSetsFlow2} and then integrating, we finally obtain that
\[
    \partial_s h(s) =  -2\partial_s(\log u_0 \circ \Phi)(s,p) h(s), \qquad h(s)=\left(\frac{u_0(p)}{u_0(\Phi(s,p))}\right)^2 g_{\Sigma_p}.
\]
Thus $\Phi^*g = \d s^2 + f_p(s)^2 g_{\Sigma_p}$ with $f_p(s) = u_0(p)/u_0(\Phi(s,p))$, and the claim follows. It is also quite straightforward to notice that the image of $\Phi$, by maximality, is a connected component of $A$.

\par\medskip
\noindent\textbf{Step 3.} \emph{The claim of the statement holds at any point $p \in Z$ that is an isolated point of $(Z \setminus \Sigma_p) \cup \{p\}$.} \par
The idea is that $\Sigma_p$ is a boundary component of the regions of $A$ adjacent to it, which are already isometric to warped products by \textbf{Step 2}. \\
By assumption, there exists $r > 0$ such that $B_r(p) \cap Z \subset \Sigma_p$. Since $\Sigma_p$ is a boundary component of an open set $\Omega_p$ of class $C^{2,\alpha}$, up to taking $r$ smaller, we have that $B_r(p) \setminus \Sigma_p$ has two connected components $B^\pm$, both contained in $A$. Let $W$ be the connected component of $A$ that contains $B^+$ and fix $q \in W$. By \textbf{Step 2}, the normal exponential map 
$\Phi : \R \times \Sigma_q \longrightarrow M$ restricts to an isometry from $\left((a_q,b_q) \times \Sigma_q, \mathrm{d}s^2 + f_q(s)^2 g_{\Sigma_q} \right)$ onto $W$. Along a curve of finite length in $B^+$ ending at $p$, the $1$-Lipschitz coordinate function $s$ has a finite limit, which must be an endpoint of $(a_q,b_q)$, as $|\nabla u_0|(p)=0$. Up to reversing $s$, this endpoint is $b_q$. \\
Since $\Phi$ is of class $C^1$, we have that
\[
    \Phi(b_q,\cdot)^*g = f_q(b_q)^2 g_{\Sigma_q}, \qquad f_q(b_q) \coloneqq \frac{u_0(q)}{u_0(\Phi(b_q,q))} > 0.
\]
In particular, $\Phi(b_q,\cdot)$ is an immersion. The immersed surface $\Phi(b_q,\Sigma_q)$ meets $B_r(p)$, and it is contained in $\Sigma_p$ there, since $B_r(p) \cap Z \subset \Sigma_p$ and $\Phi(b_q,\Sigma_q) \subset Z$ by continuity of $\nabla u_0$. By \eqref{eq:SliceRigidity2}, the surface $\Sigma_p$ is totally geodesic, since $\res{\nabla u_0}_{\Sigma_p}=0$. Moreover, the surfaces $\Phi(s,\Sigma_q)$ are connected components of regular level sets of $u_0$, so we can pass \eqref{eq:SliceRigidity2} to the limit and obtain that $\Phi(b_q,\Sigma_q)$ is also totally geodesic. Being complete, the two surfaces must then coincide. Lastly, the map $\Phi(b_q,\cdot)$ is clearly injective, since the geodesics $s \mapsto \Phi(s,x)$ reach $\Sigma_p$ orthogonally, all from the side of $B^+$. \\Hence the normal exponential map of $\Sigma_p$ gives the warped product structure with base $\Sigma_p$, and arguing in the same way on the side of $B^-$ the claim follows.
\end{proof}

\subsection{Proof of \cref{thm:MainSplitting}} 
We can assume that, for each $p \in Z$, there exists an open set $U_p \subset M$ containing $p$ such that $U_p \cap Z \subset \Sigma_p$ (this holds trivially if $Z=\emptyset$), otherwise \textbf{Step 1} in the proof of Proposition \ref{prop:LocalWarpedProduct} directly proves Theorem \ref{thm:MainSplitting}. This implies that every connected component of a level set of $u_0$ is of the form $\Sigma_q$, for some $q \in M$, and that, for each $q \in M$, the surface $\Sigma_q$ given by Proposition \ref{prop:ExistenceNiceSurfaces} is unique. Now fix $p \in A$. We show that the normal exponential map
\[
    \Phi : \R \times \Sigma_p \longrightarrow M, \qquad \Phi(s,x) \coloneqq \exp_x(s \nu(x))
\]
is bijective and that $\Phi^*g = \mathrm{d}s^2 + f_p(s)^2g_{\Sigma_p}$, where $f_p(s) = u_0(p)/u_0(\Phi(s,p))$. \\
We first show that $\Phi(s,\cdot)$ is injective for every $s \in \R$. Suppose that this is not the case for some $s>0$, and let
\[
    s_+ \coloneqq \inf\left\{s>0\,\middle|\,\Phi(s,\cdot)\text{ is not injective}\right\}.
\]
Then $\Phi(s_+,\Sigma_p) \subset Z$, since in $A$ the map $\Phi$ is the flow of a nowhere vanishing vector field. Arguing as in \textbf{Step 3} of \cref{prop:LocalWarpedProduct}, we obtain that $\Phi(s_+,\cdot)$ is injective and, by Proposition \ref{prop:LocalWarpedProduct}, so is $\Phi(s,\cdot)$ for $s$ close to $s_+$, contradicting the definition of $s_+$. The argument for negative $s$ is the same. By Proposition \ref{prop:LocalWarpedProduct}, iterating the gluing argument in \textbf{Step 3} of the proof of Proposition \ref{prop:LocalWarpedProduct}, we conclude that the map $\Phi$ is a local isometry from the complete warped product $(\R \times \Sigma_p,\mathrm{d}s^2+f_p(s)^2g_{\Sigma_p})$ into the connected manifold $M$, therefore it is surjective.\\
Finally, if $\Phi$ is not injective, then there are $a \neq b$ such that $\Phi(\{a\} \times \Sigma_p)$ and $\Phi(\{b\} \times \Sigma_p)$ intersect and therefore coincide, being connected components of the same level set of $u_0$. Hence there is $\epsilon \in \{-1,1\}$ such that
\[
    \Phi(\{a+s\} \times \Sigma_p)=\Phi(\{b+\epsilon s\} \times \Sigma_p), \quad \text{for all }s \in \R.
\]
If $\epsilon=-1$, then $\Phi(\{c+s\} \times \Sigma_p)=\Phi(\{c-s\} \times \Sigma_p)$ for all $s$, where $c \coloneqq (a+b)/2$. This is impossible for small $s \neq 0$, since the two surfaces lie on opposite sides of $\Phi(\{c\} \times \Sigma_p)$ in its warped neighborhood. \\
If $\epsilon=1$, then $\Phi(\{s\} \times \Sigma_p)=\Phi(\{s+d\} \times \Sigma_p)$ for all $s \in \R$, where $d \coloneqq b-a \neq 0$. Since $u_0$ takes the same value on these surfaces, we obtain that $f_p$ is $d$-periodic. In particular, there exists $t_0 \in \R$ for which $(\log f_p)''(t_0) \le 0$. We claim that this implies that $\Sigma_p$ is compact. By standard computations on the warped product $\tilde M \coloneqq (\R \times \Sigma_p,\Phi^*g)$, we have that
\[
    {\rm Sect}_{\tilde M}(\partial_s,w) = -\frac{f_p''(s)}{f_p(s)}, \quad {\rm Sect}_{\tilde M}(v,w) = \frac{K_{\Sigma_p}(x)}{f_p^2(s)}-\left(\frac{f_p'(s)}{f_p(s)}\right)^2,
\]
where $v,w \in T_{(s,x)}(\{s\}\times \Sigma_p)$ are orthonormal.
By the characterization of $\Lric$ in \eqref{eq:SliceRigidity2}, we have that
\[
    {\rm Sect}_{\tilde M}(\partial_s,w) \le {\rm Sect}_{\tilde M}(v,w).
\]
Combining the two, we obtain that
\[
    K_{\Sigma_p}(x) \ge f_p'(s)^2-f_p(s)f_p''(s) = -f_p(s)^2 (\log f_p)''(s), \quad \text{for every }(s,x)\in\R\times\Sigma_p.
\]
Choosing $s=t_0$, we obtain that $K_{\Sigma_p}\ge0$ on $\Sigma_p$. As shown in \textbf{Step 1} of the proof of Proposition \ref{prop:LocalWarpedProduct}, this implies that $\Sigma_p$ is compact. But then $M = \Phi([0,|d|] \times \Sigma_p)$ is compact, which contradicts the fact that $M$ has at least two ends.

\begin{remark}\label{rem:RigidityEigenfunction}
We record explicitly the fact that in this section we proved that if $(M^3,g)$ is as in the assumptions of \cref{thm:MainSplitting} with $u_0>0$ such that $-2\Delta u_0 + \Lric u_0 \ge0$, then $-2\Delta u_0 + \Lric u_0 = 0$ and, identifying $(M,g)$ with the warped product given by \cref{thm:MainSplitting}, then the warping function $f$ is proportional to $u_0^{-1}$.
\end{remark}

\section{Examples in dimension $n\neq 3$}\label{sec:Examples}

\subsection{$2$-dimensional example.} In this section, a Riemannian surface $(\Sigma, g)$ is said to be hyperbolic if its Gaussian curvature is constantly equal to $-1$. The next result provides an example that covers the $2$-dimensional case of \cref{thm:Examples}. A different example based on a similar construction is given in \cite[Proposition 3]{AntonelliLiSweeney26}.

\begin{theorem}
\label{counterexamplen2}
There exists a complete hyperbolic Riemannian surface $(\Sigma, g)$ with infinite area such that
\[
    \lambda_1(-\Delta) = 1/4,
\]
and $\Sigma$ is homeomorphic to the standard connected orientable topological surface of genus $1$, $0$ boundary components and $2$ punctures.\\
In particular, $(\Sigma, g)$ satisfies $\lambda_1(-4 \Delta + \Lric)\ge0$, it has exactly two ends and it is not isometric to a $2$-dimensional warped product.
\end{theorem}

It will be clear from the proof of \cref{counterexamplen2} that it is possible to construct infinitely many non-homeomorphic examples satisfying the claims of \cref{counterexamplen2}. In fact, these examples can be obtained by taking suitable quotients of the $2$-dimensional hyperbolic space.

In what follows, we will denote by $\D := \left( \{x \in \R^2 \,\,:\,\, |x|<1 \} , \frac{4}{(1-|x|^2)^2} g_e \right)$ the Poincaré disk model of the $2$-dimensional hyperbolic space, where $|\cdot|$ denotes Euclidean norm, and $g_e$ is the Euclidean metric. It will be convenient to think of $\D$ as a subset of the Euclidean plane $\R^2$. In this sense, we denote $\partial \D := \{ x \in \R^2 \,\,:\,\, |x|=1\}$.

\begin{definition}[Exponent of convergence]
\label{exponent of convergence}
Suppose $\Gamma$ is a discrete subgroup of isometries of $\D$.
The \textit{exponent of convergence} of $\Gamma$ is defined by
\begin{equation}
    \label{exponentofconvergence}
    \delta \coloneqq \inf\left\{s \geq 0 \, : \, \sum_{T\in\Gamma}e^{-s\dist(z,Tz)} < +\infty \right\},
\end{equation}
for some $z\in \mathbb{D}$, where $\dist(\cdot, \cdot)$ denotes distance in $\D$. It is easy to check that the definition of $\delta$ is independent of the choice of $z \in \D$.
\end{definition}

\begin{remark}
\label{remarkondelta}
Suppose $(\Sigma,g)$ is a geometrically finite hyperbolic surface with infinite area. By \cite[Theorem~7.1]{Borthwick16}, the spectrum $\sigma(-\Delta)$ consists of at most finitely many eigenvalues in the range $(0,1/4)$ and of the interval $[1/4, \infty)$.
Moreover, it follows from \cite[Proposition~14.17]{Borthwick16} that the discrete spectrum $\sigma_d(-\Delta)$
is empty if and only if $\delta \le 1/2$.
\\
Coupling the two results, we obtain that if $\delta \le 1/2$, then $\sigma(-\Delta)=[1/4,\infty)$. Hence
\[
    \delta \leq 1/2 \quad\implies\quad \lambda_1(-\Delta):= \inf\left\{ \int_\Sigma |\nabla \varphi|^2 \,\,:\,\, \int_\Sigma \varphi^2 =1, \, \varphi \in C^\infty_c(\Sigma) \right\} = \frac14.
\]
\end{remark}

\begin{definition}[Schottky group]\label{def:schottky}
Let $\tilde D_1,\ldots,\tilde D_{2r}$ be disjoint open Euclidean disks whose boundaries intersect $\partial \mathbb{D}$ orthogonally. Denote $D_i:= \tilde D_i \cap \D$ for any $i=1,\ldots, 2r$.\\
For each $j=1,\ldots,r$, let $S_j$ be an orientation preserving isometry of $\D$ (with respect to the hyperbolic metric) taking $\partial D_j$ to $\partial D_{j+r}$ and mapping the exterior of $D_j$ onto the interior of $D_{j+r}$. Extend the indexing cyclically, so that for all $j\in\mathbb{Z}$,
\[
S_{j+2r} := S_j, \qquad S_{j+r} := S_j^{-1}.
\]
The subgroup $\Gamma$ of isometries of $\D$ generated by the maps $S_1,\dots,S_r$ is said to be a \emph{Schottky group}.
\end{definition}

\begin{remark}\label{rem:BasicsSchottky}
Let $\Gamma$ be a Schottky group generated by $r$ isometries as in \cref{def:schottky}. It can be proved that $\Gamma$ is isomorphic to the free group generated by $r$ symbols \cite[Section II.B]{DeLaHarpe00}. Moreover, it follows from the construction of $\Gamma$ that its action on $\D$ is free and properly discontinuous.
\end{remark}

\begin{lemma}
    Let $\Gamma$ be a Schottky group generated by $r$ isometries as in \cref{def:schottky}. Denote
    \begin{equation}
    \label{definitiondistance}
        d \coloneqq \min_{i \neq j} \dist(\partial D_i, \partial D_j) > 0.
    \end{equation}
    Then the exponent of convergence of $\Gamma$ satisfies
\begin{equation}
    \label{estimateondelta}
    \delta \le \frac{\log(2r-1)}{d}.
\end{equation}
\end{lemma}
\begin{proof}
    Let $F:=\mathbb{D} \setminus \cup_{i \in \{1,\dots,2r\}} \overline{D_i}$ and fix $o \in F$. Take $\gamma \in \Gamma \setminus \{ I\}$ and write it as a reduced word (recall \cref{rem:BasicsSchottky}) as
    \[
        \gamma \coloneqq S_{k_n}\dots S_{k_1},
    \]
    in particular that $ k_{i+1} \neq k_i + r$ for $i=1,\ldots, n-1$. Define
    \[
        W_i \coloneqq S_{k_n}\dots S_{k_{i+1}} \quad \text{for $i=0,\ldots,n$}, \qquad E_i \coloneqq W_i(D_{k_i+r}) \quad \text{for $i=1,\ldots,n$},
    \]
    so that $W_0 = \gamma$ and $W_n = I$ is the identity. Notice that
    \[
        E_i = S_{k_n}\dots S_{k_{i+2}} S_{k_{i+1}}(D_{k_i+r}) \subset S_{k_n}\dots S_{k_{i+2}}(D_{k_{i+1}+r}) = W_{i+1}(D_{k_{i+1}+r})=E_{i+1},
    \]
    where we used that $ k_{i+1} \neq k_i + r$ for $i=1,\ldots, n-1$, hence in particular $D_{k_i + r}\subset \D \setminus D_{k_{i+1}}$ is mapped into $D_{k_{i+1}+r}$ by $S_{k_{i + 1}}$.\\
    Now we have that
    \[
        \partial E_{i+1} = W_{i+1}(\partial D_{k_{i+1}+r}), \qquad \partial E_{i} = W_{i+1}S_{k_{i+1}}(\partial D_{k_{i}+r}),
    \]
    so applying the isometry $(W_{i+1}S_{k_{i+1}})^{-1}$ and using that $S_j^{-1}(\partial D_{j+r})=\partial D_j$ for any $j \in \Z$, we obtain 
    \begin{equation}
    \label{boundarydistance}
    \begin{split}
        \dist(\partial E_i, \partial E_{i+1}) & = 
        \dist((W_{i+1}S_{k_{i+1}})^{-1}(\partial E_i), (W_{i+1}S_{k_{i+1}})^{-1}(\partial E_{i+1})) \\&=
        \dist(\partial D_{k_{i}+r}, \partial D_{k_{i+1}}) \overset{\eqref{definitiondistance}}{\ge} d.
    \end{split}
    \end{equation}
    Since $E_n= D_{k_n+r}$, then $o \in \mathbb{D} \setminus E_n$. Also, $o \in F$, hence $S_{k_1}(o) \in D_{k_1+r}$, and thus $\gamma(o) \in E_1$. Finally notice that $E_i$ is a domain given by the intersection of $\D$ with an open Euclidean disk orthogonal to $\partial \mathbb{D}$, for any $i=1,\ldots, n$.\\
    Therefore, since $\gamma(o) \in E_1 \subset E_2 \subset \ldots \subset E_n$ and $o \in \D \setminus E_n$, the minimizing geodesic $\alpha$ from $o$ to $\gamma(o)$ intersects the boundary of $E_i$ exactly once, for any $i=1,\ldots, n$. Recalling the lower bound \eqref{boundarydistance} on the distance between the boundaries of two consecutive $E_i$'s, we estimate
    \begin{equation}
    \label{lengthofgeodesicsegment}
        \dist(o,\gamma(o)) \ge \sum_{i =1}^{n-1} \dist(\partial E_i \cap \alpha, \partial E_{i+1} \cap \alpha) \overset{\eqref{boundarydistance}}{\ge} d(n-1).
    \end{equation}
    There are exactly $2r(2r-1)^{n-1}$ reduced words of length $n\ge 1$ in a free group generated by $r$ symbols. Therefore, if $s>0$, then
    \[
        \sum_{\gamma \in \Gamma} e^{-s \dist(o, \gamma(o))} \overset{\eqref{lengthofgeodesicsegment}}{\le} 1 + \sum_{n \ge 1} 2r(2r-1)^{n-1} e^{-s d(n-1)},
    \]
    which converges whenever $(2r-1)e^{-sd} < 1$, that is for any $s > \log(2r-1)/d$. Hence the claim follows by definition of exponent of convergence $\delta$.
\end{proof}

\begin{proof}[Proof of \cref{counterexamplen2}]
Let $D_1,\ldots,D_6 \subset \D$ be given by the intersection of $\D$ with Euclidean open disks $\tilde D_1, \ldots, \tilde D_6$ of the same radius (sufficiently small so that the disks are mutually disjoint) orthogonal to $\partial \mathbb{D}$, centered on the rays through $e^{ik\pi/3}$ for $k=0,\ldots, 5$, numbered as in \cref{fig:Schottky}.

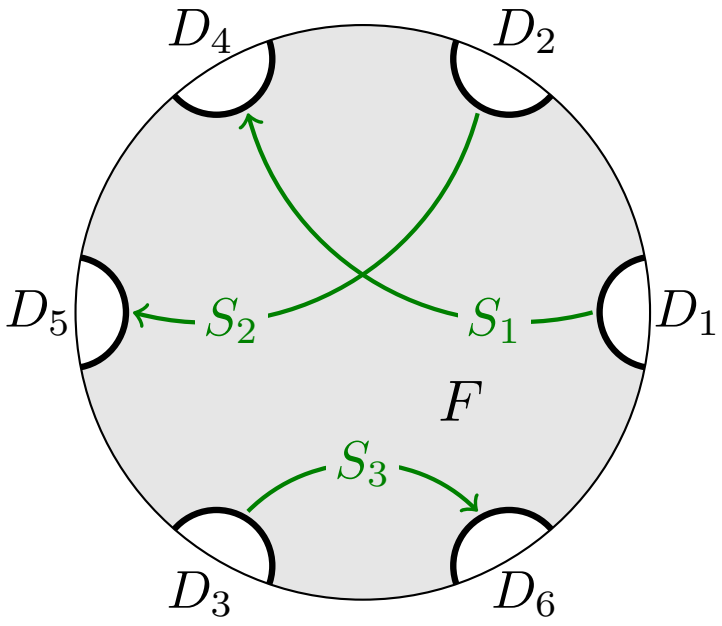
\begin{figure}[H]
  \centering
\begin{tikzpicture}[scale=1.9]

\def\th{11}
\pgfmathsetmacro{\cc}{1/cos(\th)}   
\pgfmathsetmacro{\rr}{tan(\th)}     

\begin{scope}
  \clip (0,0) circle (1);
  \fill[black!10] (0,0) circle (1);
  \foreach \a in {0,60,...,300}{\fill[white] (\a:\cc) circle (\rr);}
\end{scope}

\begin{scope}
  \clip (0,0) circle (1);
  \foreach \a in {0,60,...,300}{\draw[very thick] (\a:\cc) circle (\rr);}
\end{scope}

\draw (0,0) circle (1);

\foreach \a/\name in {0/1, 60/2, 120/4, 180/5, 240/3, 300/6}{
  \node[font=\small] at (\a:1.13) {$D_{\name}$};}

\node at (318:0.46) {$F$};

\tikzset{gen/.style={->,thick,green!50!black},
         genlab/.style={font=\small,green!50!black,inner sep=1.5pt,fill=black!10}}

\draw[gen] (0:0.80)   to[bend left=45] node[genlab,pos=0.22] {$S_1$} (120:0.80);
\draw[gen] (60:0.80)  to[bend left=45] node[genlab,pos=0.78] {$S_2$} (180:0.80);
\draw[gen] (240:0.80) to[bend left=45] node[genlab,pos=0.5]  {$S_3$} (300:0.80);

\end{tikzpicture}
\caption{The disks $D_1,\dots,D_6$, the fundamental domain $F$ and the generators $S_1,S_2,S_3$.}
\label{fig:Schottky}
\end{figure}

Let $S_j$ pair $D_j$ with $D_{j+3}$ as in
Definition~\ref{def:schottky} for $j=1,2,3$, where we choose $S_1$ to be the hyperbolic translation, by $\dist(\partial D_1,\partial D_4)$, along the common perpendicular geodesic $\alpha:\R\to\D$ to $\partial D_1$ and $\partial D_4$, and let $\Gamma=\langle S_1,S_2,S_3\rangle$ be the Schottky group generated by these isometries. Then the quotient
$\Sigma=\D/\Gamma$ is a smooth, connected, orientable, complete, infinite-area (see \cite[Section 15.1]{Borthwick16}) hyperbolic surface.\\
Notice that $F:=\D \setminus \cup_{j=1}^6 D_j$ is a fundamental domain for the covering $\D \to \Sigma$.
Since $\chi(F)=1$ and we glue $r=3$ pairs of sides, then $\chi(\Sigma)=1-r=-2$. 
Hence $\Sigma$ is homeomorphic to an orientable surface of genus ${\rm g}$ with $p\ge 1$ punctures. Hence $\chi(\Sigma)=-2=2-2{\rm g} -p$, and two possibilities may occur: ${\rm g}=1$ and $p=2$, or ${\rm g}=0$ and $p=4$. Parametrize $\alpha$ by arclength so that $\alpha(t)\in D_1$ for $t$ negative enough and $\alpha(t)\in D_4$ for $t$ positive enough. Since $\alpha$ is the axis of $S_1$, passing to the quotient, the geodesic $\alpha$ is mapped onto a closed geodesic $\bar \alpha$ in $\Sigma$. Since $\partial D_2$ is identified with $\partial D_5$ in the quotient, it follows that $\Sigma \setminus \bar \alpha$ is connected, hence ${\rm g}\ge 1$. It follows that $\Sigma$ has the topology claimed in the statement.

Finally, let $d \coloneqq \min_{i \neq j} \dist(\partial D_i, \partial D_j) > 0$. Notice that if the Euclidean radii of the disks $\tilde D_i$'s are taken sufficiently small, then we can ensure $d\geq2\log5$. By \eqref{estimateondelta}, we then get that $\delta\leq\log5/d\leq\frac12$. Therefore, by Remark \ref{remarkondelta}, we conclude that $ \lambda_1(-\Delta) = \frac{1}{4}$.
\end{proof}

\subsection{Higher dimensional examples.}

Below we denote by $(\S^k,g_k)$ the standard unit sphere of dimension $k$, for any integer $k>1$, while $\d \vartheta^2$ denotes the metric on the standard $\S^1$.

\begin{proposition}\label{thm:CounterexampleHighDim}
Let $n \in \N$ with $n\ge 4$ and $k \coloneqq n-2$. Then there exist smooth positive linearly independent functions $f,g:\R\to (0,\infty)$ such that the $n$-dimensional Riemannian manifold
\begin{equation*}
(M^n,g) = \Big(\R \times \S^1 \times \S^k , \d s^2 + f(s)^2 \d \theta^2 + g(s)^2 g_k \Big),
\end{equation*}
is complete, has two ends, and there holds $\lambda_1\left( -\frac{4}{n-1}\Delta+\lambda_{\rm Ric}\right)\geq0$. It follows that such manifold is not isometric to a warped product.
\end{proposition}

\begin{proof}
We choose
\[
    g(s) = \frac{\delta e^{2s}}{\cosh s}, \qquad f(s)=g'(s)=(2-\tanh s)g(s),        
\]
where $\delta > 0$ will be chosen small enough. In the orthonormal frame $\{\partial_s, f(s)^{-1} \partial_\theta, g(s)^{-1} \partial_i\}$, where $\{\partial_i\}$ is an orthonormal frame on the round sphere $\S^k$, the Ricci tensor is diagonal with eigenvalues
\begin{equation*}
    \lambda_1(s) = -\frac{f''(s)}{f(s)}-k\frac{g''(s)}{g(s)}, \qquad \lambda_2(s) = (k-1)\frac{1-g'(s)^2}{g(s)^2}-\frac{g''(s)}{g(s)}-\frac{f'(s)g'(s)}{f(s)g(s)},
\end{equation*}
of multiplicity $2$ and $k$ respectively. For $\delta>0$ small enough, depending on $k$, it can be proved that
\begin{equation*}\label{eq:EigenvalueCounterexample}
\Lric = \Lric(s) = \lambda_1(s) =  -\frac{f''(s)}{f(s)}-k\frac{g''(s)}{g(s)}.
\end{equation*}
The Riemannian volume measure of $(M,g)$ is $\d {\rm vol}=e^{W(s)} \de s \de \vartheta \de {\rm vol}_{g_k}$, where $W(s)\coloneqq \log(f(s)g(s)^k)$. Now consider the function $u_0 = e^{-W(s)/2}>0$. Using the formula for the Laplacian on a doubly warped product, we obtain
\begin{equation*}\label{eq:LaplacianCounterexample}
    -\frac{4}{n-1}\frac{\Delta u_0}{u_0} = \frac{2W''(s)+W'(s)^2}{n-1}.
\end{equation*}
Exploiting
\[
\Lric(s) = -W''(s)-\frac{W'(s)^2}{n-1} - \frac{k}{n-1} \left( \left(\log\frac{f(s)}{g(s)} \right)'\right)^2,
\]
a direct computation shows that
\[
    -\frac{4}{n-1}\frac{\Delta u_0}{u_0}+\Lric \ge 0.
\]
\end{proof}

\section{Applications}\label{sec:Applications}

\subsection{Rigidity of CMC and minimal immersions}

This subsection leads to the proof of \cref{thm:NEWcatenoideINTRO}.

\begin{lemma}\label{lem:Algebrico}
Let $(L^4,g_L)$ be a Riemannian manifold with $\Ric_{2,L} \ge0$. Suppose that $\Ric_L(v,v)=0$ for some unit vector $v \in T_pL$. Then $R_L(v,\cdot,\cdot,\cdot)=0$ at $p$.
\end{lemma}

\begin{proof}
Let $\{v,v_1,v_2,v_3\}$ be an orthonormal basis of $T_pL$. Since
\[
0=2\Ric_L(v,v)= \Ric_{2,L}(v,v_1,v_2) + \Ric_{2,L}(v,v_1,v_3) + \Ric_{2,L}(v,v_2,v_3),
\]
it follows that $R_L(v,v_i,v_i,v)=0$ for $i=1,2,3$. As the basis is arbitrary, then $R_L(v,u,u,v)=0$ for any $u$ orthogonal to $v$.\\
Let $u,w$ be such that $\{v,u,w\}$ forms an orthonormal triple. Let $v_t = \cos t \, v + \sin t \, w$ and $w_t= -\sin t \, v + \cos t \, w$. Hence $v_t,w_t$ are orthonormal for any $t$ and $R_L(v_t,w_t,w_t,v_t) = R_L(v,w,w,v)=0$. Hence
\[
0 \le \Ric_{2,L}(v_t, u, w_t) = R_L(v_t,u,u,v_t) + R_L(v_t,w_t,w_t,v_t) = R_L(v_t,u,u,v_t).
\]
Also $R_L(v,u,u,v)=0$, hence $0 = \tfrac{\d}{\d t} R_L(v_t,u,u,v_t) |_{t=0} = 2 R_L(v,u,u,w) $.\\
Now for arbitrary nonzero vectors $u,w \in v^\perp$, splitting $w= \Braket{w,u}u/|u|^2 + w^\perp$, the previous identity implies that $R_L(v,u,u,w) =0$. Hence, by polarization, it follows that $R_L(v,u,u',w) = - R_L(v,u',u,w)$ for any $u,u',w \in v^\perp$. Hence the first Bianchi identity yields
\[
\begin{split}
    0 &= R_L(v,u,u',w) + R_L(v,u',w,u) + R_L(v,w,u,u') 
    = 3R_L(v,u,u',w),
\end{split}
\]
for any $u,u',w \in v^\perp$. Decomposing vectors along $v$ and on $v^\perp$ now shows that $R_L(v,u_1,u_2,u_3)=0$ for any $u_1,u_2,u_3 \in T_pL$.
\end{proof}

In what follows, we write $\lambda_1(-\gamma\Delta + V) \ge0$ for any H\"older continuous function $V$ on a Riemannian manifold $(M,g)$ and for any $\gamma\ge 0$ to mean that $\int_M \gamma|\nabla\varphi|^2 + V\varphi^2 \ge 0$ for any $\varphi \in C^\infty_c(M)$. Recall that this is equivalent to the existence of a positive function $u_0 \in C^{2,\alpha}_{\rm loc}$ such that $-\gamma\Delta u_0 + Vu_0 \ge 0$ pointwise on $M$.

\begin{lemma}\label{lem:CondizioniSpettraliImmersions}
Let $M^3\to (L^4, g_L)$ be a complete, two-sided, $\delta$-stable CMC immersed hypersurface, and denote by $g$ the induced metric on $M$. Suppose that
\begin{itemize}
    \item either $\delta\ge \frac{1}{2\sqrt{2}}$,
    \item or $\delta\ge \frac13$ and the immersion is minimal,
\end{itemize}
and denote $\delta_0:= \frac{1}{2\sqrt{2}}$ in the first case and $\delta_0:= \frac{1}{3}$ in the second one. Then $(M,g)$ satisfies
\[
\int_M 2|\nabla\varphi|^2 + \Lric \varphi^2 \ge \int_M 
\Big[\Ric_{2,L}(e_{\Lric}, e_{\Lric}^\perp) + 2\delta \, \Ric_L(\nu,\nu) + 2\big(\delta - \delta_0 \big)|B|^2  \Big]\varphi^2 \ge 0,
\]
for any $\varphi \in C^\infty_c(M)$, where
\[
\Ric_{2,L}(e_{\Lric}, e_{\Lric}^\perp) \Big|_p:= \max\left\{ 
\Ric_{2,L}(e, v_1,v_2) \,\,:\,\,
\Ric_M(e,e) = \Lric, \, \{e,v_1,v_2\} \text{ orthonormal basis of $T_pM$}
\right\}.
\]
\end{lemma}

\begin{proof}
The Gauss equation implies
\[
\Ric_M(v,w) = \underbrace{\Braket{H, B(v,w)} - \sum_{j=1}^3 \Braket{B(v,e_j), B(w,e_j)}}_{=:T(v,w)} + \sum_{j=1}^3 R_L(v,e_j,e_j, w),
\]
where $B$ is the second fundamental form of the immersion, for any tangent vectors $v,w$ on $M$, where $\{e_1,e_2,e_3\}$ is any local orthonormal basis along $M$. Representing $T$ on an orthonormal basis $\{e_1,e_2,e_3\}$ of eigenvectors for $B$ reads
\[
T(e_i,e_k)= 
\begin{cases}
    k_i(H-k_i) & \text{if $i=k$,}\\ 
    0 & \text{if $i\neq k$,}
\end{cases}
\]
where the $k_i$'s denote principal curvatures. Minimizing $(k_1,k_2,k_3) \mapsto k_1(k_2+k_3)$ over the sphere $\sum_i k_i^2 = |B|^2$ shows that $T(e_i,e_k) \ge -\frac{1}{\sqrt{2}}|B|^2 \delta_{ik}$. Hence, if $e$ is a unit tangent vector along $M$ at some $p\in M$ such that $\Lric = \Ric_M(e,e)$, completing to an orthonormal basis $\{e,v_1,v_2\}$ of $T_pM$ that realizes the maximum in the definition of $\Ric_{2,L}(e_{\Lric},e_{\Lric}^\perp)$, we get
\[
\Lric = T(e,e) + \Ric_{2,L}(e,v_1,v_2) \ge -\frac{1}{\sqrt{2}} |B|^2 + \Ric_{2,L}(e_{\Lric}, e_{\Lric}^\perp).
\]
For $\delta\ge \frac{1}{2\sqrt{2}}$ we get
\[
\begin{split}
\int_M &|\nabla\varphi|^2 + \frac12 \Lric \varphi^2 \ge 
\int_M |\nabla\varphi|^2 - \frac{1}{2\sqrt{2}} |B|^2 \varphi^2  +\frac12  \Ric_{2,L}(e_{\Lric}, e_{\Lric}^\perp) \varphi^2 \\
& \ge \int_M |\nabla\varphi|^2 - \delta (|B|^2 +\Ric_L(\nu,\nu)) \varphi^2 
+ \left(\delta \Ric_L(\nu,\nu) + \Big( \delta - \frac{1}{2\sqrt{2}} \Big) |B|^2
+\frac12  \Ric_{2,L}(e_{\Lric}, e_{\Lric}^\perp) \right)\varphi^2 ,
\end{split}
\]
for any $\varphi \in C^\infty_c(M)$, where $\nu$ is a unit normal along $M$. Hence the $\delta$-stability condition for $\delta\ge \frac{1}{2\sqrt{2}}$ proves the claim in the first case.

If now $H=0$ and $\delta\ge \frac13$, for an orthonormal basis $\{e_1,e_2,e_3\}$ of eigenvectors for $B$, we have $T(e_i,e_k) = -k_i^2 \delta_{ik} \ge -\frac23 |B|^2 \delta_{ik}$. Repeating the previous estimate using now this lower bound for $T$ proves the claim in the second case.
\end{proof}

\begin{theorem}\label{thm:NEWcatenoideFULL}
Let $M^3\to (L^4, g_L)$ be a complete, two-sided, $\delta$-stable CMC immersed hypersurface, and denote by $g$ the induced metric on $M$. Suppose that
\begin{itemize}
    \item either $\delta\ge \frac{1}{2\sqrt{2}}$,
    \item or $\delta\ge \frac13$ and the immersion is minimal,
\end{itemize}
and denote $\delta_0:= \frac{1}{2\sqrt{2}}$ in the first case and $\delta_0:= \frac{1}{3}$ in the second one.

\smallskip

If $\Ric_{2,L} \ge0$, then one of the following holds.
\begin{enumerate}
\itemsep0.2cm

    \item $M$ has one end.

    \item The immersion is totally geodesic and there exists a compact Riemannian manifold $(N^2,g_N)$ with Gaussian curvature $K_N\ge 0$ such that $(M,g)$ is isometric to the product $(\R\times N , \d t^2 + g_N)$. Moreover, $R_L(\nu, \cdot, \cdot, \cdot) = R_L(\partial_t, \cdot,\cdot,\cdot)=0$ along $M$.

    \item The immersion is minimal, it is not totally geodesic, $\delta=\delta_0$, and there exists a compact Riemannian manifold $(N^2,g_N)$ and a positive smooth function $f:\R\to(0,\infty)$ such that $(M,g)$ is isometric to the warped product $(\R\times N , \d t^2 + f^2(t) g_N)$, and $f$ solves
    \[
    (f')^2 + \frac{1}{2}f f'' = 1 \qquad \text{on $\R$.}
    \]
    Moreover, $R_L(\nu, \cdot, \cdot, \cdot) = R_L(\partial_t, \cdot,\cdot,\cdot)=0$ along $M$, $(N,g_N)$ has Gaussian curvature $K_N>0 $, and the second fundamental form of the immersion never vanishes, it has an eigenvalue $\alpha=\alpha(t)\neq0$ of multiplicity one with eigenvector $\partial_t$, and an eigenvalue $\beta=\beta(t)\neq0$ of multiplicity two with eigenspace $T_xN$, for any $(t,x) \in M$.
\end{enumerate}

If $L=\R^4$, then either $M$ has one end, or $M\to \R^4$ is a catenoid.
\end{theorem}

\begin{proof}
We can assume that $M$ has at least two ends. By \cref{lem:CondizioniSpettraliImmersions}, there holds $\lambda_1(-2\Delta + \Lric)\ge0$, hence there exists a positive function $u_0 \in C^{2,\alpha}_{\rm loc}(M)$ such that $-2 \Delta u_0 + \Lric u_0 \ge0$. Moreover
\begin{equation}\label{eq:zaq1}
\int_M 2|\nabla\varphi|^2 + \Lric \varphi^2 \ge \int_M 
\Big[\Ric_{2,L}(e_{\Lric}, e_{\Lric}^\perp) + 2\delta \, \Ric_L(\nu,\nu) + 2\big(\delta - \delta_0 \big)|B|^2  \Big]\varphi^2 ,
\end{equation}
for any $\varphi \in C^\infty_c(M)$. \cref{thm:MainSplitting} and \cref{rem:RigidityEigenfunction} imply that $(M,g)$ is isometric to a  warped product $(\R  \times N , \d t^2 + f^2(t) g_N)$ for some compact $(N^2,g_N)$ and a positive smooth function $f = c u_0^{-1}$ for some $c>0$, $\Lric = \Ric(\partial_t,\partial_t)$, and $-2\Delta u_0 +\Lric u_0=0$. Testing \eqref{eq:zaq1} with $\varphi= u_0 \eta$, where $\eta \in C^\infty_c(\R)$, implies
\begin{equation}\label{eq:zaq2}
\int_{-\infty}^\infty 2 |N| (\eta')^2 \de t \ge \int_{-\infty}^\infty \eta^2 \left( \int_N \Ric_{2,L}(e_{\Lric}, e_{\Lric}^\perp) + 2\delta \, \Ric_L(\nu,\nu) + 2\big(\delta - \delta_0 \big)|B|^2    \de{\rm vol}_{g_N} \right) \de t .
\end{equation}
Letting $\eta\nearrow1$ pointwise on $\R$ with $\int_{-\infty}^\infty (\eta')^2 \de t \to 0$, it follows that $\Ric_{2,L}(e_{\Lric}, e_{\Lric}^\perp)   = \Ric_L(\nu,\nu) \equiv 0$ on $M$, hence $\Ric_{2,L}(\partial_t, e_1,e_2)\equiv 0$ on $M$ for any orthonormal basis $\{e_1,e_2\}$ along $TN$. By \cref{lem:Algebrico}, $\Ric_L(\nu,\nu)=0$ implies $R_L(\nu,\cdot,\cdot,\cdot)=0$ along $M$. Moreover, if $\{e_1,e_2\}$ is an orthonormal basis of $T_xN$, for some $(t,x) \in M$, then $0\le \Ric_{2,L}(\partial_t, \nu, e_i) = R_L(\partial_t, e_i, e_i, \partial_t)$, whence
\[
0 \le R_L(\partial_t, e_1, e_1, \partial_t) + R_L(\partial_t, e_2, e_2, \partial_t) \le  \Ric_{2,L}(e_{\Lric}, e_{\Lric}^\perp) =0.
\]
Hence $\Ric_L(\partial_t,\partial_t)=0$, and then $R_L(\partial_t, \cdot,\cdot,\cdot)=0$ along $M$ by \cref{lem:Algebrico}. Also notice that
\begin{equation}\label{eq:zaq}
    R_L(e_1,e_2,e_2,e_1) = \Ric_{2,L}(e_1,e_2,\partial_t) \ge 0,
\end{equation}
that is, the ambient sectional curvature is nonnegative on planes $T_xN$ for any $(t,x) \in M$.\\
Furthermore, if $\delta>\delta_0$ then \eqref{eq:zaq1} and \eqref{eq:zaq2} imply that the immersion is also totally geodesic. In such a case we have
\[
-2 \frac{f''}{f} = \Ric_M(\partial_t, \partial_t)  =0, 
\]
whence $f$ is constant, and the expression for $K_N$ given by combining the identities for the Riemann tensor on a warped product with the Gauss equation (see \eqref{eq:RXYYX} below) implies $K_N\ge 0$. This shows that if $\delta>\delta_0$ then item (2) holds.

\medskip

So it remains to consider the case $\delta=\delta_0$, in which case we want to prove that either (2) or (3) holds.
Within this proof, we project the second fundamental form $B$ of the immersion in direction $\nu$, i.e. $B(v,w) := \langle \nabla^{L}_vw, \nu \rangle$. In the rest of the proof, we shall denote by $X,Y,Z$ vector fields or vectors that are tangent to $N$.\\
Combining identities for the Riemann tensor on a warped product with the Gauss equation, using $R_L(\partial_t, \cdot,\cdot,\cdot)=0$ and $R_L(X,Y,Y,X)\ge0$ by \eqref{eq:zaq}, we find
\begin{equation}\label{eq:RtXYt}
R_M(\partial_t, X, Y, \partial_t ) = - \frac{f''}{f} \Braket{X,Y} = B(\partial_t, \partial_t) B(X,Y) - B(\partial_t, Y) B(\partial_t, X),
\end{equation}
\begin{equation}\label{eq:RXYYX}
	\begin{split}
        \frac{K_N - (f')^2}{f^2} &=
		R_M(X,Y,Y,X) \\ &\ge B(X,X) B(Y,Y) -B(X,Y)^2  
		\qquad \text{if $\{X,Y\}$ is a $g$-orthonormal basis of $TN$,} 
	\end{split}
\end{equation}
and
\begin{equation}\label{eq:RtXYZ}
	0= R_M(\partial_t, X, Y, Z)  = B(\partial_t, Z) B (X,Y) - B(\partial_t, Y) B(X,Z).
\end{equation}
Notice from \eqref{eq:RtXYt} that if $B\equiv 0$, then $f$ is constant, and the claim in item (2) holds. Hence, from now on, we can assume that the immersion is not totally geodesic and we want to prove that item (3) holds.

We introduce the notation
\begin{equation}\label{eq:SFFalphaS}
\begin{split}
	B(\partial_t, V) &:= \alpha \Braket{\partial_t, V} + \Braket{S, V} \qquad \forall\, V \in TM, 
	\qquad
	B(X,Y) := \Braket{- \nabla^{L}_X \nu, Y} = \Braket{W(X), Y  },
\end{split}
\end{equation}
for some field $S$ tangent to $N$, and a symmetric tensor $W:TN\to TN$, i.e., such that $\Braket{W(X),Y}= \Braket{X,W(Y)}$. Combining \eqref{eq:RtXYt} with \eqref{eq:SFFalphaS} we find
\begin{equation}\label{eq:star}
-\frac{f''}{f}\Braket{X,Y} = \alpha\Braket{W(X),Y} - \Braket{S,X} \Braket{S,Y}.
\end{equation}

We look for an upper bound on $|f'|$. Let $J:=\{ t \in \R \,\,:\,\, \alpha(t,x) =0, S(t,x)=0 \,\forall\,x \in N\}$. If $J=\R$, then \eqref{eq:star} implies $f''\equiv 0$, hence $f>0$ forces $f$ to be constant, hence $f'\equiv0$. So suppose $J\neq\R$ and let $t \not\in J$. Suppose there is $x \in N$ such that $S(t,x)\neq0$. Hence we can let $\{S/|S|, Y\}$ be an orthonormal basis of $T_xN$. Testing \eqref{eq:RtXYZ} with $Z=S/|S|$, inserting \eqref{eq:SFFalphaS}, implies $\Braket{W(X),Y}=0$ for any $X$ tangent to $N$. Hence \eqref{eq:RXYYX} with $X=S/|S|$ gives
\[
\frac{K_N-(f')^2}{f^2} \ge 0, \qquad (f'(t))^2 \le K_N(x) \le \max_N K_N.
\]
If instead $S(t,\cdot)=0$, then $\alpha(t,x)\neq0$ for some $x \in N$, as $t \not \in J$. At such $(t,x)$, \eqref{eq:star} yields $\Braket{W(X),Y} = -f''/(\alpha f) \Braket{X,Y}$ for any $X,Y \in T_xN$. Hence for an orthonormal basis $\{X,Y\}$ of $T_xN$, \eqref{eq:RXYYX} gives
\[
\frac{K_N-(f')^2}{f^2} \ge  \left(  \frac{f''}{\alpha f} \right)^2 \ge0,
\qquad
(f'(t))^2 \le K_N(x) \le \max_N K_N.
\]
All in all, $(f'(t))^2  \le \max_N K_N$ for $t \not \in J$. On the other hand, if $t \in {\rm int}(J)$, then $\alpha\equiv0, S\equiv 0$ on some open set of the form $(t-\eps, t+\eps)\times N$, hence \eqref{eq:star} implies $f''=0$ on $(t-\eps,t+\eps)$, hence $f'$ is constant on such interval, and an upper bound on $(f')^2$ is given by its value at the endpoints of the interval.

Therefore, in any case there holds
\begin{equation}\label{eq:BoundFprimo}
(f'(t))^2 \le \max\left\{ 0, \max_N K_N \right\} \quad \forall\, t \in \R.
\end{equation}
Hence $f$ has at most linear growth, which implies that
\begin{equation}\label{eq:ZeroBottomLaplacian}
    \inf \left\{ \int_M |\nabla \varphi|^2 \,\,:\,\, \varphi \in C^\infty_c(M), \int_M \varphi^2=1\right\}
    \le \inf \left\{ 
    \int_{-\infty}^\infty (h')^2 f^2 \de t \,\, : \,\,
    h \in C^\infty_c(\R) , \, \int_{-\infty}^\infty h^2 f^2 \de t =1
    \right\} =0.
\end{equation}
Hence, the assumed $\delta$-stability implies that the immersion is minimal.

Observe from \eqref{eq:SFFalphaS} that $\alpha + {\rm Tr}(W) = H =0$, where ${\rm Tr}(W):= \sum_{i=1}^2\Braket{W(e_i),e_i}$ for an orthonormal basis $\{e_1,e_2\}$ of $TN$. Hence tracing \eqref{eq:star} we find
\begin{equation*}
 -2 \frac{f''}{f} = \alpha {\rm Tr}(W) - |S|^2 = -\alpha^2 -|S|^2 ,
\end{equation*}
whence $f''\ge0$ and $\R\setminus J = \{f''>0\}$. 
On the other hand, if $f$ is constant, it follows that $B\equiv 0$. Indeed, in such a case we have $\alpha=S=0$ and $\nabla_{\partial_t} X =\nabla_X \partial_t =0$, hence using $R_L(\partial_t,\cdot,\cdot,\cdot)=0$ the Codazzi equation implies
\[
\begin{split}
\partial_t (B(X,Y)) = (\nabla_XB)(\partial_t ,Y) = X( B(\partial_t, Y) ) - B(\partial_t, \nabla_XY) =0.
\end{split}
\]
Hence $\int_N |B|^2 \de {\rm vol}_N$ is independent of $t$. Hence the $\delta$-stability condition together with \eqref{eq:ZeroBottomLaplacian} forces $B\equiv 0$.

Therefore $f$ is not constant and  $J\neq\R$. Observe that if $t_0\in\R$ is such that $f''(t_0)>0$, then $S(t_0,x)=0$ for any $x \in N$. Indeed, if not, then we can take an orthonormal basis $\{S/|S|,Y\}$ of $T_xN$ for some $x \in N$. Hence \eqref{eq:RtXYZ} with $Z=S/|S|$ implies $\Braket{W(X),Y}=0$ for any $X$ tangent to $N$, and thus \eqref{eq:RtXYt} with $X=Y$ would imply $f''(t_0)=0$. So for any $x \in N$, we find an orthonormal basis of eigenvectors of $B$ at $(t_0,x)$ given by a triple $\{\partial_t, e_1,e_2\}$, with $e_1,e_2 \in T_x N$. Denoting $\beta_i:=B(e_i,e_i)$, \eqref{eq:RtXYt} implies
\[
0\neq -\frac{f''(t_0)}{f(t_0)} = \alpha \beta_1 = \alpha\beta_2. 
\]
Hence all eigenvalues are nonzero, $\beta_1=\beta_2=:\beta$, and minimality forces $\alpha = -2 \beta$. Moreover \eqref{eq:RXYYX} implies
\[
\frac{K_N(x) - (f'(t_0))^2}{f^2(t_0)} \ge \beta^2 = -\frac12 \alpha \beta = \frac12 \frac{f''(t_0)}{f(t_0)}.
\]
By arbitrariness of $x\in N$, we find that $K_N$ is strictly positive, and $\alpha, \beta$ are independent of $x\in N$.\\
The previous computation holds at any $t$ such that $f''(t)>0$, hence at any $t\not\in J$. Therefore, on $\R\setminus J \times N$ we can write
\begin{equation*}
    B(\partial_t,\partial_t) = \alpha = -2 \beta ,
    \qquad
    B(\partial_t, X) = 0,
    \qquad
    B(X,Y) = \beta \Braket{X,Y},
\end{equation*}
and $\alpha=\alpha(t), \beta = \beta(t)$. The previous computations also give
\begin{equation}\label{eq:Beta1}
    f'' = 2\beta^2 f \qquad \text{on $\R\setminus J$.}
\end{equation}
Moreover, using $R_L(\partial_t, \cdot, \cdot, \cdot) =0$, we can exploit the Codazzi equation, together with identities for the Levi-Civita connection on a warped product, to deduce
\[
\begin{split}
    (\nabla_{\partial_t} B) ( X,Y) & = \beta' \Braket{X,Y} + \beta (\langle\underbrace{\nabla_{\partial_t}X}_{f'/f \, X} ,Y \rangle + \langle \underbrace{\nabla_{\partial_t}Y}_{f'/f \, Y},X \rangle ) - B(\nabla_{\partial_t}X,Y) - B(\nabla_{\partial_t}Y,X) \\
    & = \beta' \Braket{X,Y} \\
    &= (\nabla_X B) ( \partial_t,Y)  \\
    &= - B(
    \underbrace{\nabla_X \partial_t }_{f'/f \, X} , Y) - B(\partial_t, \nabla_XY)
    \\
    &= - \beta \frac{f'}{f} \Braket{X,Y} - B(\partial_t, \nabla^N_XY - \Braket{X,Y}f'/f\, \partial_t) \\
    &= (\alpha-\beta) \frac{f'}{f} \Braket{X,Y},
\end{split}
\]
whence
\begin{equation}\label{eq:Beta2}
    \beta' = -3 \frac{f'}{f} \beta \qquad \text{on $\R\setminus J$.}
\end{equation}
Integrating \eqref{eq:Beta2} implies $\beta(t) = C/f^3(t)$ on any component of $\R \setminus J$. Then \eqref{eq:Beta1} implies $f'' = 2C^2/f^5$ on any component of $\R \setminus J$. Hence $f''>0$ on $\R$, $J=\emptyset$, and \eqref{eq:Beta1} and \eqref{eq:Beta2} hold on $\R$. Using $f'' = 2C^2/f^5$ it is readily checked that
\[
\left( (f')^2 + \frac12 f f''\right)' \equiv 0,
\qquad
(f')^2 + \frac12 f f'' = c >0,
\]
on $\R$. Renaming $f/\sqrt{c}$ and $cg_N$ into $f$ and $g_N$ respectively, the full claim in item (3) follows.

Finally, if $L=\R^4$ and $M$ has at least two ends, it cannot be totally geodesic and it is a minimal immersion carrying a warped product structure as in item (3). Also, being the immersion two-sided, $N$ must be orientable, hence $K_N>0$ implies that $N$ is diffeomorphic to $\S^2$. Moreover, as $\R^4$ is flat, we have equality in \eqref{eq:RXYYX}, which forces
\[
K_N(x) = (f')^2 + f^2\beta^2 \overset{\eqref{eq:Beta1}}{=} (f')^2 + \frac12 ff'' = 1,
\]
for any $x \in N$, whence $(N,g_N)$ is isometric to the standard round sphere $(\S^2, g_{\S^2})$.

Recall that we know that in this case $B$ never vanishes on $M$, and it has an eigenvalue $\alpha$ of multiplicity one, and an eigenvalue $\beta$ of multiplicity two. It is hence now possible to conclude as at the end of the proof of \cite[Theorem 1.13]{CatinoMariMastroliaRoncoroni}. Invoking \cite[Corollary (4.4)]{DoCarmoDajczer83}, and denoting by $F:M\to \R^4$ the given immersion, it follows that $F( M)\subset C$ for some catenoid $C\subset \R^4$. Moreover $F$ is a local isometry, thus \cite[Lemma 5.6.4]{Petersenbook} implies that $F:M\to C$ is a Riemannian covering. Since $C$ is simply connected, the covering is an isometry, and $M\to \R^4$ is a catenoid.
\end{proof}

\subsection{Codimension one homology}

The full characterization of codimension one homology groups for manifolds with nonnegative spectral Ricci will exploit the following topological lemma. The following result is possibly known to experts in the field, but we could not find an explicit and sufficient reference in the literature.

\begin{lemma}\label{lem:2EndCovering}
Let $G$ be an abelian group.
Let $(M^n,g)$, with $n\ge 2$, be an $n$-dimensional noncompact complete Riemannian manifold such that $H_{n-1}(M;G)\neq 0$. Then there exists a connected regular finite-sheeted Riemannian covering $\pi:(\widehat M, \widehat g) \to (M,g)$ such that $\widehat M$ has at least two ends.
\end{lemma}

\begin{proof}
Without loss of generality, we assume that $M$ has one end. We claim that either $H_{n-1}(M;\Z)\neq0$ or $H_{n-1}(M;\Z_p)\neq 0$ for a prime number $p$. Indeed, by the universal coefficients theorem for homology \cite[Theorem 3A.3]{HatcherBOOK} there is an exact sequence
\[
0 \to H_{n-1}(M;\Z) \otimes G \to H_{n-1}(M;G) \to {\rm Tor}(H_{n-2}(M;\Z), G) \to 0.
\]
Hence, if $H_{n-1}(M;\Z)=0$, then ${\rm Tor}(H_{n-2}(M;\Z), G) \cong H_{n-1}(M;G) \neq 0$. Hence $H_{n-2}(M;\Z)$ contains an element of finite order, otherwise \cite[Proposition 3A.5(3)]{HatcherBOOK} implies that ${\rm Tor}(H_{n-2}(M;\Z), G)=0$. Hence there is a prime number $p$ and an element $\alpha \in H_{n-2}(M;\Z)$ of order $p$. Applying the universal coefficients theorem for homology again with respect to the group $\Z_p$ then reads
\[
0 \to \underbrace{H_{n-1}(M;\Z)}_0 \otimes \Z_p \to H_{n-1}(M;\Z_p) \to {\rm Tor}(H_{n-2}(M;\Z), \Z_p) \to 0,
\]
and \cite[Proposition 3A.5(5)]{HatcherBOOK} implies that ${\rm Tor}(H_{n-2}(M;\Z), \Z_p) = \ker (H_{n-2}(M;\Z) \overset{\times p}{\longrightarrow} H_{n-2}(M;\Z)) \neq 0$, hence $ H_{n-1}(M;\Z_p) \cong {\rm Tor}(H_{n-2}(M;\Z), \Z_p) \neq 0$.

From now on, we additionally assume that: either $M$ is oriented, in which case denote $R= \Z$ or $R=\Z_p$ such that $H_{n-1}(M;R)\neq0$; or $M$ is non orientable and $H_{n-1}(M;\Z_2)\neq0$, in which case denote $R=\Z_2$. Poincaré duality for noncompact manifolds \cite[Theorem 3.35]{HatcherBOOK} implies that $H^1_c(M;R)\neq0$. Let $K_i \subset K_{i+1}$ be an exhaustion of $M$ by smooth connected compact sets such that $M\setminus K_i$ is connected for any $i$ (this is possible since $M$ has one end). Then the exact sequence for relative cohomology \cite[p. 200]{HatcherBOOK} contains
\[
0\to \underbrace{H^0(M;R)}_R \to \underbrace{H^0(M\setminus K_i;R)}_R \to H^1(M,M\setminus K_i;R) \to H^1(M;R) ,
\]
hence $H^1(M,M\setminus K_i;R) \to H^1(M;R)$ is injective. Since $H^1_c(M;R)$ coincides with the direct limit $\varinjlim H^1(M,M\setminus K_i;R)$, it follows that there exists an injection $0\neq H^1_c(M;R) \overset{j}{\to} H^1(M;R) \cong {\rm Hom}(\pi_1(M);R)$, where the last isomorphism follows from \cite[Theorem 3.2]{HatcherBOOK} since ${\rm Hom}(H_1(M;\Z);R)\cong {\rm Hom}(\pi_1(M);R)$ as $R$ is abelian. So there exists a nonzero homomorphism $0\neq \varphi = j(\beta): \pi_1(M) \to R$ for some $\beta \in H^1_c(M;R)$. In particular, there exists a compact set $K\subset M$ such that $U:=M\setminus K$ is connected and $\varphi(\iota_*(\pi_1(U)))=0$, where $\iota:U\to M$ is the inclusion.
If $R=\Z$ and $\varphi(\pi_1(M)) = k \Z$, we can compose $\varphi$ with the projection onto $\Z_q$ for a prime $q$ that is coprime with $k$, thus getting a nonzero homomorphism $\pi_1(M) \to \Z_q$. All in all, in any case we obtain a nonzero homomorphism $\psi:\pi_1(M) \to \Z_q$ for some prime $q$. Hence $\psi$ is surjective.

We set $\widehat M$ to be the connected covering of $M$ corresponding to the subgroup $\ker \psi$ of $\pi_1(M)$. Since $\iota_*(\pi_1(U))\subset \ker \psi$, we can lift the inclusion $\iota:U \to M$ to a map $\widehat\iota:U\to \widehat M$ into the covering space. Moreover $\iota = \pi \circ \widehat\iota$, hence $\pi|_{\widehat\iota(U)}$ is a trivial covering. Hence $\pi^{-1}(U)$ coincides with a disjoint union of connected open sets $\widehat U_1, \ldots, \widehat U_q$, each homeomorphic to $U$, and, up to renaming, $\widehat\iota:U \to \widehat U_1$ is a homeomorphism. Since $\psi$ is $\Z_q$-valued, $\pi$ is $q$-sheeted, thus $\pi^{-1}(K)$ is compact. Hence $\widehat M \setminus \pi^{-1}(K) = \widehat U_1 \cup \ldots \cup \widehat U_q$ implies that $\widehat M$ has $q\ge 2$ ends. This establishes a proof under the assumption that $M$ is oriented, or $M$ is non orientable and $H_{n-1}(M;\Z_2)\neq 0$.

If $M$ is non orientable and $H_{n-1}(M;\Z_2)= 0$, we still know that $H_{n-1}(M;R)\neq0$, where $R=\Z$ or $R=\Z_p$ for a prime $p\neq 2$. We first consider the $2$-sheeted orientable cover $\pi':M'\to M$. If $M'$ has at least two ends, the proof follows. Otherwise, if $M'$ has only one end, one checks that the previous construction applies to $M'$. Let $\tau_*:H_{n-1}(M;R) \to H_{n-1}(M';R)$ be the transfer map. The composition $\pi'_*\circ \tau_*:H_{n-1}(M;R) \to H_{n-1}(M;R)$ coincides with the map $\pi'_*\circ \tau_* = 2\, {\rm id}$. So if $R=\Z_p$, since $p\neq 2$, multiplication by $2$ on $H_{n-1}(M;R)$ is injective, hence $H_{n-1}(M';R)\neq 0$. While if $R=\Z$, applying again \cite[Theorem 3A.3, Proposition 3A.5(5)]{HatcherBOOK} we find the exact sequence
\[
0 \to \underbrace{H_n(M;\Z)}_0 \otimes \Z_2 \to  \underbrace{H_n(M; \Z_2)}_{0} \to \underbrace{{\rm Tor}(H_{n-1}(M;\Z), \Z_2)}_{\ker(H_{n-1}(M;\Z) \overset{\times 2}{\longrightarrow}H_{n-1}(M;\Z) ) } \to 0,
\]
whence $\ker(2\, {\rm id} ) = \ker (\pi'_*\circ \tau_*) =0$ on $H_{n-1}(M;\Z)$, and once again $H_{n-1}(M';R)\neq 0$.\\
Performing the above construction starting from $M'$ we find a regular $q$ sheeted covering $P:\widehat{M'} \to M'$ such that $\widehat{M'}$ has at least two ends. However, the composition $\pi'\circ P$ is not regular in general. So we let $H:=(\pi'\circ P)_*(\pi_1(\widehat{M'})) < \pi_1(M)$. Since the index of $\pi'_*(\pi_1(M'))$ in $\pi_1(M)$ is $2$, and that of $P_*(\pi_1(\widehat{M'}))$ in $\pi_1(M')$ is $q$, the index of $H$ in $\pi_1(M)$ is $2q$. We can then take the normal core $\widehat H := \bigcap_{\gamma \in \pi_1(M)} \gamma^{-1} H \gamma \lhd \pi_1(M)$, and let $\pi:\widehat M \to M$ be the regular covering associated with $\widehat H$. Since the normal core of a group with finite index has finite index as well, the covering $\pi$ is finite. Since $\widehat H < H$, then there is a covering map $p:\widehat M \to \widehat{M'}$, which implies that $\widehat M$ has at least two ends as well.
\end{proof}

The next lemma classifies smooth quotients of warped products $(\widehat{M}, \widehat{g})=(\R \times \widehat{N}, \d t^2 + \widehat{f}^2 g_{\widehat{N}})$ over \emph{compact} cross-sections $(\widehat{N}^{n-1},  g_{\widehat{N}})$, without any assumptions on $\widehat f$ apart from its strict positivity and smoothness. The proof passes through the observation that isometries of $(\widehat{M}, \widehat{g})$ are of the form $(t,x) \mapsto ( b t + c , \phi(x) )$ for $\phi \in {\rm Iso}(\widehat{N})$, and $c \in \R$, $b \in\{1,-1\}$ such that $\widehat f(bt+c)=\widehat f(t)$ for any $t\in \R$. Here compactness of $\widehat{N}$ is crucial. In fact, isometries on warped products do not necessarily preserve the assigned warped product structure, as, e.g., isometries in Euclidean space split as $\R^n= \R \times \R^{n-1}$ show. However, assuming an isometry preserves the structure of a general warped product manifold, then a classification is available \cite[Lemma 5.1]{HePetersenWylie}. In the next result we exploit the idea of relating warped products with functions having Hessian proportional to the metric, which is classical \cite[Theorem 4.3.3, Theorem 5.7.4]{Petersenbook}.\\
Even though the next lemma is overall elementary, we could not find a proof in the literature that covers exactly our statement in its full generality. So we provide a proof for the convenience of the reader.

\begin{lemma}\label{lem:ClassificazioneQuozientiDiWarped}
Let $G$ be an abelian group. Let $(\widehat{M}, \widehat{g})=(\R \times \widehat{N}, \d t^2 + \widehat{f}^2 g_{\widehat{N}})$ for some compact Riemannian $(n-1)$-manifold $(\widehat{N}^{n-1},  g_{\widehat{N}})$ and a positive smooth function $\widehat{f}$. Let $\Gamma$ be a subgroup of the isometries of $(\widehat{M},\widehat{g})$ acting freely and properly discontinuously on $\widehat{M}$. Let $(M,g):=\widehat{M}/\Gamma$ be the Riemannian quotient with respect to $\Gamma$, and suppose $M$ is not compact.

Then one of the two following possibilities occurs.
    \smallskip
    
    \begin{itemize}
\itemsep0.2cm

        \item The manifold $(M,g)$ is isometric to a warped product $(\R\times N , \d t^2 + f^2(t) g_N)$, for some compact $(N^{n-1},g_N)$ and $f:\R\to(0,\infty)$.\\
        Moreover: $H_{n-1}(M;G)\cong G$ if $M$ is orientable; $H_{n-1}(M;G) \cong \ker (G \overset{\times 2}{\longrightarrow} G)$ if $M$ is non orientable.
        
        \item The manifold $(M,g)$ is isometric to the one-ended warped quotient
        \[
        \frac{(\R\times N , \d t^2 + f^2(t) g_N)}{(t,x) \sim (-t, J(x))},
        \]
        for some compact $(N^{n-1},g_N)$, an even function $f:\R\to(0,\infty)$, and an isometry $J:N\to N$ such that $J^2={\rm id}_{{N}}$ without fixed points.\\
        Moreover: $H_{n-1}(M;G) \cong \ker (G \overset{\times 2}{\longrightarrow} G)$ if $M$ is orientable, or if $M$ and $N/\Braket{J}$ are both non orientable; $H_{n-1}(M;G)\cong G$ if $M$ is non orientable and $N/\Braket{J}$ is orientable.
    \end{itemize}
\end{lemma}

\begin{proof}
We first claim that if $v:\widehat{M}\to \R$ solves $\widehat\nabla^2 v = h\, \widehat{g}$ for some smooth function $h$, then $v$ is a function depending on $t$ only.

Indeed, if $X$ is a field on $\widehat{N}$, computing $\widehat\nabla^2 v(\partial_t, X)$ implies $\partial_t(X v) = \widehat{f}'/\widehat{f} Xv$, hence $Xv(t,x) = (\widehat f(t)/\widehat f(0)) Xv(0,x)$. This implies $X[ v(t,\cdot) - (\widehat f(t)/\widehat f(0)) v(0,\cdot)]=0$ on $\widehat{N}$, hence there exist two functions $z:\widehat{N}\to \R$ and $w:\R\to \R$ such that $v(t,x) = \widehat f(t) z(x) + w(t)$. We wish to prove that $z$ is constant.\\
Computing $\widehat{\nabla}^2 v(\partial_t, \partial_t)$ yields $h = \widehat f'' z + w''$. Inserting into the calculation for $\widehat{\nabla}^2 v(e_i,e_j)$, where $\{e_i\}_{i=1}^{n-1}$ a local orthonormal frame on $(\widehat{N}, g_{\widehat{N}})$, shows that
\[
\nabla_{\widehat{N}}^2 z = \Big[ \underbrace{( \widehat f \, \widehat f'' - (\widehat f')^2)}_{A(t)} \, z + \underbrace{(\widehat f w'' - \widehat f'w')}_{B(t)} \Big] g_{\widehat{N}}.
\]
Evaluating at two different points $(t_1,x)$ and $(t_2,x)$ implies
\[
(A(t_2)-A(t_1)) z(x)  = B(t_1) -B(t_2).
\]
Then, if by contradiction $z$ is non constant on $\widehat{N}$, then $A(t)\equiv A \in \R$ is constant with respect to $t$.
Moreover $\Delta_{\widehat{N}} z = (n-1) (A z + B)$. Since $\widehat{N}$ is compact, there exist a maximum point $x_2 \in \widehat{N}$ and a minimum point $x_1 \in \widehat{N}$ for $z$ on $\widehat{N}$. Hence
\[
0 \le \Delta_{\widehat{N}} z(x_1) -  \Delta_{\widehat{N}} z(x_2) = (n-1) A (z(x_1) - z(x_2)),
\]
and thus $A \le 0$. If $A<0$, then $\widehat f\widehat f'' - (\widehat f')^2 \equiv A <0$ for $t \in \R$. Hence $(\widehat f\widehat f'' - (\widehat f')^2)'\equiv 0$, which implies $(\widehat f''/\widehat f)'=0$, whence $\widehat f''= C \widehat f$ for some $C \in \R$, and $(\widehat f')^2 = C\widehat f^2 - A$. If $C< 0$, then $\widehat f>0$ is strictly concave, giving a contradiction. If $C \ge 0$, then $(\widehat f')^2 \ge -A >0$, hence $\widehat f$ is strictly monotone with $|\widehat f'| \ge \sqrt{-A}>0$, contradicting $\widehat f>0$. Therefore $A=0$, and then $\Delta_{\widehat{N}} z = (n-1) B$ is constant on $\widehat{N}$, which is compact, hence $B=0$ and $z$ is constant on $\widehat{N}$.

We can now prove that any isometry in $\Gamma$ must be of the form $F_{b,c,\phi}(t,x) = ( b t + c , \phi(x) )$ for $\phi \in {\rm Iso}(\widehat{N})$, and $c \in \R$, $b \in\{1,-1\}$ such that $\widehat f(bt+c)=\widehat f(t)$ for any $t\in \R$.\\
Denote by $F=(F_1(t,x), F_2(t,x))$ an isometry, and let $V(t) := \int_0^t \widehat f(s) \de s$ be a primitive of $\widehat f$. Then $\widehat{\nabla}^2 V = \widehat f'(t) \widehat{g}$. In particular, since $F$ is an isometry, this implies that the function $v:= V \circ F$ solves
\[
\widehat{\nabla}^2 v |_{(t,x)} 
= \widehat f'(F_1(t,x)) \widehat{g}.
\]
Hence the first part of the proof implies that $V(F_1(t,x), F_2(t,x))$ only depends on $t$. So if $X$ is a vector field on $\widehat{N}$ we obtain $0=Xv = \widehat f(F_1) X F_1$, hence $XF_1 (t,x)=0$ for any $t,x$, and thus $F_1=F_1(t)$ only depends on $t$.\\
The fact that $F$ is an isometry also implies that
\[
\begin{split}
    0 &= \widehat{g}(\partial_t, X)
= \widehat{g}(\d F(\partial_t), \d F (X)) 
= \widehat{g}( F_1' \partial_t + \partial_t F_2 , \d_x F_2 (X) ) 
= \widehat{g}(\partial_t F_2 , \d_x F_2 (X) ) 
\\&= \widehat{f}^2(F_1(t)) g_{\widehat{N}}(\partial_t F_2 , \d_x F_2 (X) ),
\end{split}
\]
for any vector field $X$ on $\widehat{N}$. Since $\d_x F_2: T_x \widehat{N}\to T_{F_2(t,x)} \widehat{N}$ is surjective for any $(t,x)$, and $\widehat{f}>0$, then $\partial_t F_2=0$, hence $F_2=F_2(x)$ only depends on $x$. The fact that $1=|\partial_t|^2 = |F_1'|^2$ implies $F_1(t)= bt + c$ for $b=\pm 1$ and $c \in \R$. While for any field $X,Y$ on $\widehat{N}$, $F$ being an isometry implies
\[
\widehat{f}^2(t) g_{\widehat{N}}(X,Y) = \widehat{f}^2(bt+c) g_{\widehat{N}}(\d F_2(X),\d F_2(Y)) ,
\]
that is the pull-back metric $F_2^* g_{\widehat{N}} =\frac{\widehat{f}^2(t)}{\widehat{f}^2(bt+c)} g_{\widehat{N}}$, for any $t \in \R$. However, $F_2:\widehat{N}\to \widehat{N}$ is a diffeomorphism, hence
\[
{\rm vol}\left(\widehat{N} , g_{\widehat{N}}\right) = 
{\rm vol}\left(\widehat{N} , F_2^* g_{\widehat{N}}\right) = \left(\frac{\widehat{f}(t)}{\widehat{f}(bt+c)}\right)^{n-1} {\rm vol}\left(\widehat{N} , g_{\widehat{N}}\right),
\]
which implies $\widehat{f}(t) = \widehat{f}(bt+c)$ for any $t$, and in turn that $F_2$ is an isometry.

Let $F_{b,c,\phi} \in \Gamma$. If $b=1$ and $c\neq0$, then $\widehat{M}/\Braket{F_{1,c,\phi}}$ would be compact, and so would be $M$. Hence isometries in $\Gamma$ are either of the form $F_{1,0,\phi}(t,x) = (  t , \phi(x) )$ or $F_{-1,c,\phi}(t,x) = ( - t + c , \phi(x) )$ for $c \in \R$. If there were two isometries $F_{-1,c_1,\phi_1}, F_{-1,c_2,\phi_2} \in \Gamma$ with $c_1\neq c_2$ then the composition $F_{-1,c_1,\phi_1} \circ F_{-1,c_2,\phi_2} = F_{1,c_1-c_2,\phi_1\circ\phi_2}$ would be of the form $F_{1,c,\psi}$ with $c=c_1-c_2\neq0$. Hence, up to translation along the factor $t$, we can assume that each isometry that swaps the two ends of $\widehat{M}$ is of the form $F_{-1,0,\phi}$ for some $\phi \in {\rm Iso}(\widehat{N})$.

The family of isometries of the form $F_{1,0,\phi}$ in $\Gamma$, i.e., those that do not swap the two ends of $\widehat{M}$, forms a normal subgroup $H$ of $\Gamma$. The subgroup $H$ can be clearly identified with a subgroup of ${\rm Iso}(\widehat{N})$. Since the action of $H$ on $\widehat{N}$ is necessarily free and properly discontinuous, and $\widehat{N}$ is compact, then $H$ is finite. We consider the intermediate quotient $M' :=\widehat{M}/H$, identified with $\R \times N$ where $N:= \widehat{N}/H$.

If $H=\Gamma$, then $M=M'$. In this case, $H_{n-1}(M;G) \cong H_{n-1}(N;G)$, and $M$ is orientable if and only if $N$ is. Therefore $H_{n-1}(M;G) \cong G$ if $M$ is orientable, while $H_{n-1}(M;G) \cong \ker(G\overset{\times 2}{\longrightarrow}G)$ if $M$ is non orientable (this follows, e.g., by applying \cite[Corollary 3.28, Theorem 3A.3]{HatcherBOOK} on $N$).

If $H$ is a proper subgroup of $\Gamma$, then the homomorphism $\Gamma\ni F_{b,0,\phi}\mapsto b\in\{\pm1\}$ is surjective, with kernel $H$. Thus the index of $H$ in $\Gamma$ is $2$. Fix an element $T:=F_{-1,0,\sigma}\in\Gamma$. Then $\Gamma=H\cup TH$ and $ T^2\in H$. Since $H$ is normal in $\Gamma$, the isometry
$\sigma$ induces a well-defined isometry
\[
J:N=\widehat N/H\to N,\qquad
J([x])=[\sigma(x)].
\]
Moreover, since $T^2\in H$, we have $\sigma^2\in H$, and then $J^2=\mathrm{id}_N$. Notice that $J$ has no fixed points. Indeed, if $J([x])=[x]$, there exists $F_{1,0,\phi}\in H$ such that $\sigma(x)=\phi(x)$, contradicting the freeness of the action.\\
Now, since in this case $\widehat{f}(t) = \widehat{f}(-t)$, renaming $\widehat{f}$ into $f$, we can write that $(M,g)$ is isometric to the quotient
\[
\frac{(\R \times N, \d t^2 + f^2(t) g_N)}{(t,x) \sim (-t, J(x))}.
\]
Call $P:= N /\Braket{J}$. Then $P$ is a deformation retract of $M$. Consider, indeed, the maps $H_s(t,x) := ((1-s)t,x)$, for $(t,x) \in M'$ and $s \in [0,1]$; since $H_s \circ (-t,J) =  (-t,J) \circ H_s$, the map $H_s$ induces a deformation retract on $M$ that fixes $\{0\}\times P$. Therefore $H_{n-1}(M;G)\cong H_{n-1}(P;G)$ and
\begin{equation}\label{eq:OmologiaP}
	H_{n-1}(P;G) \cong \begin{cases}
		G & \text{if $P$ is orientable},\\
		\ker(G\overset{\times 2}{\longrightarrow}G) & \text{if $P$ is non orientable}.
	\end{cases}
\end{equation}
Now if $M$ is orientable, since $\{0\}\times P$ is one-sided in $M$, it follows that $P$ must be non orientable, hence $H_{n-1}(M;G)\cong \ker(G\overset{\times 2}{\longrightarrow}G) $ in this case. The remaining possible cases listed in the lemma follow by \eqref{eq:OmologiaP}.
\end{proof}

\begin{proof}[Proof of \cref{thm:Codimension1Homology}]
Let $u_0 \in C^{2, \alpha}_{\rm loc}(M)$ be a positive function such that $-\gamma \Delta u_0 + \Lric u_0 \ge 0$. Composing with the projection $\pi: (\widehat{M}, \widehat{g})\to (M,g) $ of a Riemannian covering, it follows that the spectral assumption \eqref{eq:SpectralAssumptionHomology} passes to the covering space. Hence the proof readily follows by combining \cref{lem:2EndCovering}, the spectral splitting theorems \cref{thm:MainSplitting} and \cref{thm:SpectralSplittingAPX}, and the classification \cref{lem:ClassificazioneQuozientiDiWarped}.
\end{proof}

\begin{remark}
Comparing \cref{thm:Codimension1Homology} with \cite[Theorems 1.1, 1.2]{ShenSormani}, it appears that \cref{thm:Codimension1Homology} includes one possibility that is not covered in \cite{ShenSormani}. More precisely, \cite[Theorem 1.2]{ShenSormani} does not include the possibility of a non orientable manifold $(M^n,g)$ which is a one-ended flat normal bundle over a compact non orientable manifold.
We observe here that such a possibility can, in fact, occur: there exists a non orientable flat manifold $(M^3,g)$ that is a one-ended quotient over non orientable compact manifold. In such a case there holds $H_2(M;\Z_2) \cong \Z_2 \cong \ker(\Z_2\overset{\times 2}{\longrightarrow} \Z_2)$. This is case (1) in the following example.

There exist flat manifolds $(M^3,g)$ isometric to one-ended quotients
\[
\frac{(\R\times N , \d t^2 + g_N)}{(t,x) \sim (-t, J(x))},
\]
for some compact $(N^2,g_N)$ and some fixed-point-free isometry $J:N\to N$ with $J^2={\rm id}_{N}$, such that
\begin{enumerate}
\item $M$ and $N/\Braket{J}$ are both non orientable,

\item $M$ is non orientable and $N/\Braket{J}$ is orientable.
\end{enumerate}
Indeed, consider first $N = \R^2 / \Braket{T,\tau}$ where $T(x,y) := (x+2, y)$ and $\tau(x,y) := ( -x , y+2)$. Hence $(N,g_N)$ is isometric to a flat Klein bottle. Then $J(x,y) := (x+1,y)$ defines an isometry on $N$ without fixed points and such that $J^2 = {\rm id}_N$. Moreover $N/\Braket{J} \simeq N$ is also homeomorphic to a Klein bottle, and since $\R \times N$ is non orientable and it is a covering space for $M$, then $M$ is also non orientable. This yields an example for case (1).\\
To get an example of case (2) one can consider $N = \R^2 / \Braket{T,S}$ where $T(x,y) := (x+2, y)$ and $S(x,y) := (x , y+2)$, hence $(N,g_N)$ is isometric to a flat $2$-torus. Taking $J(x,y)=(x+1,y)$, then $N/\Braket{J} \simeq N$ is also homeomorphic to a $2$-torus, and since $(t,x)\mapsto(-t,J(x))$ does not preserve orientation, then we obtain a manifold $M$ that is not orientable.
\end{remark}

\subsection{Warped splitting of $3$-manifolds satisfying weighted Poincaré inequalities}

\begin{proof}[Proof of \cref{cor:LiWang}]
We can assume $M$ has at least two ends. Assumptions \eqref{eq:LiWangAss} imply $\lambda_1(-\Delta -\rho )\ge 0$. However, as $\rho$ is just assumed to be continuous, it is not guaranteed that one can find a function $u_0$ of class $C^{2,\alpha}_{\rm loc}(M)$ such that $-\Delta u_0 -\rho u_0 \ge 0$. Hence we first regularize $\rho$ by a sequence of inf-convolutions. Let
\[
\rho_k(x) := \max \left\{ \frac12 \Lric^-(x) ,  \inf_{y\in M} \left(  \rho(y) + k \dist(x,y) \right) \right\},
\]
for any $k \in \N$. Since $\rho\ge0$, by \eqref{eq:LiWangAss} we have $-\Lric^- \ge -2\rho$ on $M$, hence $\rho = \max\{ \rho, \frac12 \Lric^-\} \ge \rho_k$. Hence \eqref{eq:LiWangAss} implies $\lambda_1(-\Delta-\rho_k) \ge 0$. Moreover, $\rho_k \ge \frac12 \Lric^- \ge 0$, $\Lric \ge -\Lric^-\ge -2\rho_k$ and $\rho_k$ is locally Lipschitz. Hence there exists a positive function $u_k \in C^{2,\alpha}_{\rm loc}(M)$ such that $-\Delta u_k -\rho_k u_k \ge 0$, whence
\begin{equation}\label{eq:zz}
-2\Delta u_k +\Lric u_k \ge -2\Delta u_k -\Lric^- u_k \ge -2\Delta u_k -2\rho_k u_k\ge 0,
\end{equation}
on $M$. \cref{thm:MainSplitting} and \cref{rem:RigidityEigenfunction} imply that $(M,g)$ is isometric to a  warped product $(\R  \times N , \d t^2 + f^2(t) g_N)$ for some compact $(N^2,g_N)$ and a positive smooth function $f$. Moreover, $u_k=u_k(t)$ only depends on $t$, $f$ is a multiple of $u_k^{-1}$, $-2\Delta u_k +\Lric u_k=0$, $\Lric = \Ric(\partial_t,\partial_t)= 2 u_k^{-1} \Delta u_k =-2 f''/f$. From \eqref{eq:zz} we get $-2\rho_k =  -\Lric^- = \Lric = -2 f''/f$. Hence $\rho_k =\frac12 \Lric^-$  for every $k$. Since $\rho_k$ converges to $\rho$ pointwise on $M$ as $k\to \infty$, we get $\rho = \frac12 \Lric^-= f''/f$. It follows that $f$ is convex. Finally, if $\rho\not\equiv0$, then up to swapping the two ends of $M$ and up to translation, we can write  $ f(t) \ge a t$ for any $t \ge 1$, for some $a>0$. Let $\psi$ be a Lipschitz function with compact support such that $0\le \psi\le 1$ and $\psi|_{[0,1]\times N} \equiv 1$. Applying a Hardy-type inequality on $[1,\infty)$ we estimate
\[
\begin{split}
	\int_M |\nabla \psi|^2 & \ge a^2 \int_N \int_1^{+\infty}  |\partial_t \psi|^2 t^2 \de t \de {\rm vol}_N  
	\ge a^2 \int_N \psi^2(1,x)\de {\rm vol}_N(x)    = a^2 \, {\rm vol}_N  (N)>0.
\end{split}
\]
Therefore $[0,1]\times N$ has positive $2$-capacity in $([0,\infty) \times N, \d t^2 + f^2(t) g_N)$.
\end{proof}

\begin{remark}\label{rem:LiWang}
In the statement of \cite[Theorem B]{LiWangAsens}, it is also claimed that $\liminf \rho(x) >0$ as $x\to\infty$ along nonparabolic ends. However, such a conclusion appears to be incorrect, a counterexample being the manifold $(\R \times \S^2, \d t^2 + f^2(t) g_{\S^2})$ where $g_{\S^2}$ is the standard metric on the $2$-sphere and $f$ solves
\[
\begin{cases}
    f''(t)=\frac{\epsilon}{\sqrt{1+t^2}\,[1+\log(1+t^2)]^2},\\
    f(0)=1,\\
    f'(0)=0.
\end{cases}
\]
If $\eps>0$ is chosen small enough, and $\rho:= f''/f$, then $\Lric = -2 \rho$, and $u_0:= f^{-1}$ solves $-\Delta u_0 - \rho u_0=0$, implying \eqref{eq:LiWangAss}. Moreover $\sqrt{\rho}$ is asymptotic to a constant multiple of $1/(|t| \log |t|)$ at $|t|\to\infty$, hence $\rho g$ is a complete metric. Also, $\rho$ is bounded, implying the growth assumption in \cite[Theorem B]{LiWangAsens}. On the other hand $\rho \to 0$ as $|t|\to \infty$.
\end{remark}

\appendix

\section{Catenoids in $\R^{n+1}$}\label{sec:Catenoids}

Let $n\ge 3$. We recall that a catenoid in $\R^{n+1}$ is an embedded hypersurface that, up to an ambient isometry, coincides with the rotational hypersurface $C_{a,n}$ defined by the embedding
\[
(-S_{a,n}, S_{a,n}) \times \S^{n-1} \ni (s, \omega) \mapsto ( r(s) \omega, s),
\]
where $r:(-S_{a,n}, S_{a,n})\to (0,\infty)$ solves
\[
\begin{cases}
    r\, r'' -(n-1)(1+(r')^2) = 0 & \text{ on }(-S_{a,n}, S_{a,n}),\\
    r(0) = a,\\
    r'(0)=0,
\end{cases}
\]
for some constant $a>0$. Here $S_{a,n} \in (0,\infty)$ is a finite computable number, and $r(s)$ is even. For details we refer to \cite[Section 3.1]{FahkiPacard00}, and to \cite{TamZhou09}.\\
The hypersurface $C_{a,n}$ is thus isometric to $((-S_{a,n}, S_{a,n}) \times \S^{n-1}, (1+ (r')^2) \de s^2 + r^2 g_{\S^{n-1}})$. Changing variables introducing $T(s):= \int_0^s (1 + r'(\sigma)^2)^{\frac12}\d \sigma $, and letting $f(t):= r(S(t))$ where $S$ is the inverse of $T(\cdot)$, it can be checked that $T(s)\to \pm\infty$ as $s\to \pm S_{a,n}$. Hence $C_{a,n}$ is isometric to $(\R \times \S^{n-1}, \d t^2 + f^2(t) g_{\S^{n-1}})$, and $f$ is even, convex, it has linear growth at infinity, and it solves $(f')^2 + \frac{1}{n-1} f f'' \equiv 1$ on $\R$.

Conversely, if $f:\R\to (0,\infty)$ is a positive smooth function solving $(f')^2 + \frac{1}{n-1} f f'' \equiv 1$, as in the case of the warping function of a generalized catenoid, it can be checked that $f$ is even with respect to some $t_0 \in \R$, it is convex and has linear growth at infinity. Indeed, this follows noticing that $f$ must solve $(f^{2n-1}f'')' =0$, hence $f$ is convex and $(f')^2 = 1- C/f^{2n-2}$ for some $C>0$. Thus $f$ must have a global minimum at some $t_0 \in \R$, it is even around $t_0$, and linear growth at infinity also follows.

\sloppy
\printbibliography[title={References}]
\end{document}